\documentclass[nocrop]{lms}
\usepackage{amsmath,amssymb,array,booktabs}
\usepackage[numbers,square,sort&compress]{natbib}
\usepackage[hidelinks]{hyperref}
\numberwithin{equation}{section}
\numberwithin{table}{section}
\renewcommand{\theHequation}{\arabic{section}.\arabic{equation}}
\renewcommand{\theHtable}{\arabic{section}.\arabic{table}}
\newtheorem{theorem}{Theorem}
\newtheorem{proposition}[theorem]{Proposition}
\newtheorem{lemma}[theorem]{Lemma}
\newtheorem{corollary}[theorem]{Corollary}
\newnumbered{remark}{Remark}
\providecommand{\theHtheorem}{\arabic{theorem}}
\allowdisplaybreaks[1]
\journal{}

\title[Multiplicative persistence in base six]{Finite bounds and restricted digit products for multiplicative persistence in base six}
\author{Alexandre Lanier and Olivier Ami}

\classno{11A63 (primary)}
\hypersetup{pdftitle={Finite bounds and restricted digit products for multiplicative persistence in base six},pdfauthor={Alexandre Lanier and Olivier Ami}}
\extraline{This research was self-funded by the authors and received no external funding.}
\begin{document}
\maketitle
\begin{abstract}
We classify the products $2^a5^c$, $a\ge1$, $c\ge0$, whose base-six
digits lie in $\{1,2,4,5\}$, through twenty-five million digits.
An exhaustive residue sieve leaves exactly $31$ values, or $38$
when pure powers of five are included. Combining this classification,
a second exponent rectangle, a bounded odd search and exact predecessor
exclusions, we prove $P_6(N)\le5$ for every input with at most
$39\,143\,411$ base-six digits. Without a length restriction, the maximal
persistences of orbits terminating at $1,2,3,4,5$ are $1,5,2,5,1$,
respectively. We also classify odd restricted products with at most eight
digits different from five and exhibit false chains in a suffix-and-inventory
test at logarithmic depth. Any counterexample to $M(6)=5$ must terminate
at zero and exceed the finite input bound.
\end{abstract}

\section{Introduction}
Sloane formulated the multiplicative-persistence problem
\citep{Sloane1973Persistence}. Kurz recorded the base-six conjecture and the
five-step example $3629=(24445)_6$. He restricted the relevant products to
$2^a5^c$ and $3^a5^c$ and reported a suffix search with $a+c\leq10{,}000$
\citep[Sections~2 and~3.4]{Kurz2001Persistence}. Perez and Styer then proved
that $P_6(N)\leq5$ for $N<6^{10{,}000}$ and identified the nine first
iterates of the height-five inputs in that range
\citep[Theorem~7]{PerezStyer2015}. For positive inputs this is a bound of
$10{,}000$ base-six digits. Theorem~\ref{thm:pair} classifies a restricted
family with a cutoff on the length of the product. Corollary~\ref{thm:tower}
gives the earlier input-length guarantee of $13{,}798{,}008$ digits by combining
product catalogues with checks of their possible predecessors.

Lubner and Styer proved the one-step maxima for terminal digits $1$ and $5$
and conjectured that the maxima for $2$, $3$ and $4$ are $5$, $2$ and $5$,
respectively \citep[Theorem~2 and Section~3]{LubnerStyer2017}. We establish
these three conjectured maxima by closing the corresponding predecessor
fibres. In the decimal problem, Brier, Clavier, Gutsche and Naccache use
inverse fibres and fixed digit multiplicities for odd terminal digits
\citep{BrierClavierGutscheNaccache2021}. Fonga obtains a uniform valuation
bound over words with fixed non-unit digit multiplicities for primes
dividing the base \citep{Fonga2026EvenTargets}.

Theorem~2 of de Faria and Tresser gives a density-one result for the
presence of a zero digit in products of primes under a rational independence
hypothesis on their logarithms \citep{deFariaTresser2014}. Unique
factorisation verifies that hypothesis for both $\{2,5\}$ and $\{3,5\}$
in base six. In particular, the exponent pairs with zero-free expansions
have density zero in square exponent boxes in each family. The finite classifications here require
exhaustive control throughout their length domains, including exceptional
exponent pairs.

\paragraph{Comparison with the ternary digit question.}
The problem listed as Erd\H{o}s problem 406 asks when a power of two has only
digits zero and one in base three. The comparison below concerns restrictions
on expansions. Persistence in base six also imposes an exact second digit product.
\begin{center}\small
\begin{tabular}{@{}p{.20\linewidth}p{.34\linewidth}p{.36\linewidth}@{}}\toprule
 & Ternary powers of two & Odd base-six products $9^k5^c$ \\\midrule
Finite verification & $n\le 2\cdot3^{45}$ for $2^n$ \citep{Saye2022} & $L\le10^{16}$ (certificate H) \\
Bounded defects & At most 25 ones \citep{DimitrovHowe2025Powers} & At most eight digits other than five \\
Intersections & Ternary Cantor sets \citep{Lagarias2009Ternary,AbramLagarias2014i} & Infinite base-six words on $\{1,3,5\}$; finite products require termination \\
Counting & $\le 1.62 X^{\log_3 2}$ exponents $n\le X$ (Narkiewicz, as cited in \citep{Lagarias2009Ternary}) & $O(L^{\log_6 3})$ restricted products through length $L$ (inherited counting lemma) \\\bottomrule
\end{tabular}\end{center}
In the odd family, writing $t=2k$ gives $Q/6^t=5^c/2^t$; on the even side
$Q/6^a=5^c/3^a$. These are radix-point shifts. Canonical digits of the integer
are tested only up to $\min(t,L)$ or $\min(a,L)$ in the forced suffix.
For the ternary problem Idowu's preprint \citep{Idowu2026} describes
$(4^s-1)/3$ and its suffix permutation. Our affine laboratory
$(5^{5+8t}-53)/96$ has a related repunit expansion and two local components.

We count digit-product steps to the first single digit. The historical
ten-million-digit enumeration and its contraction proof appear in
Theorem~\ref{thm:pair} and Corollary~\ref{thm:tower}.
Theorem~\ref{b6:v15-pair} extends the classification to 25 million
digits and a separate exponent rectangle. The inventory cost of three
successive even products and the short-target fibre theorem then give the
input threshold $39\,143\,411$ in Corollary~\ref{b6:v15-global}.

Inverse fibres provide a second way to study the dynamics.
Theorem~\ref{b6:nz77} closes the sets of digit products ending
at a positive digit and computes their maximal persistences
without a length cutoff. Theorem~\ref{b6:odd-defects} gives an
all-length result with a fixed digit budget in the odd branch.
Theorem~\ref{b6:pair-rigidity} and
Theorem~\ref{b6:suffix-obstruction} describe what low digits
force and where a particular test using them admits false
edges. Table~\ref{tab:results-scope} records the domains.
\begin{table}[tbp]
\caption{Results and their domains. Lengths count base-six digits.}
\label{tab:results-scope}
\centering\small
\newcolumntype{P}[1]{>{\raggedright\arraybackslash}p{#1}}
\begin{tabular}{@{}P{.29\linewidth}P{.35\linewidth}P{.27\linewidth}@{}}
\toprule
Result & Domain & Conclusion \\
\midrule
Even classification & $R_2$ or $\widetilde R_2$, length at most $25\,000\,000$ &
$31$ or $38$ values \\
Input guarantee & All inputs of length at most $39\,143\,411$ &
Persistence at most $5$ \\
Positive terminals & All lengths, terminal in $\{1,2,3,4,5\}$ &
Maxima $1,5,2,5,1$ \\
Odd classification at fixed defect budget & $R_3$, at most eight
digits different from $5$ & $9,45,405,1125$ \\
Even suffix rigidity & Successor valuation $3$, with
$\min(v_2(Q),L_6(Q))\ge7$ & Two necessary suffix families \\
Suffix-and-inventory test & Chains of a fixed number of terms,
at logarithmic suffix depth & False edges can pass the test \\
\bottomrule
\end{tabular}
\end{table}

\subsection*{AI Declaration}
OpenAI Astra~6.2, used through Codex in ChatGPT Work, and Anthropic
Claude Fable~5.2 were used during mathematical exploration and manuscript
preparation. Their contributions included proposing approaches and
candidate arguments, assisting with working drafts, proof transcription
and the organisation of the exposition, generating and debugging code,
and supporting internal checks and bibliographic searches.
Codex also assisted with adapting the supplied manuscript to the
journal's format, consolidating the appendices and administrative
declarations, and checking the resulting source package.
The mathematical arguments and exact computations supporting the stated
results are presented in this article and its reproducibility archive;
AI-generated suggestions are not used as substitutes for those arguments
or computations.

\subsection*{Computational software}
The finite searches and certificate checks use Python~3 and C++17
programs, including GCC/OpenMP and GMP for the relevant implementations.
The historical inverse-fibre suite also uses SymPy. That suite records a
tested environment with Python~3.12.14, SymPy~1.14.0, GCC~14.2.0 and
GMP~6.3.0; this does not assert that every archived run used the same
environment. The extended even search uses exact integer bounds and
modular arithmetic, with explicit checks on the range of machine
integers. The archive retains the source programs, certificate files,
run records and separate instructions for short checks and full replays.
Other exploratory software in the historical snapshot is identified in
its own campaign records and is not additional evidence for the claims
of this article.

\section{Digit products and exact chains}
\label{b6:foundations}

Let $b\ge2$ be an integer base. We use the canonical base-$b$ expansion,
with no leading zeros and with the one-digit word $0$ representing zero.
For $n\ge0$, let $L_b(n)$ denote its length and $f_b(n)$ the product of its
digits, so $f_b(0)=0$ and $f_b(d)=d$ for $0\le d<b$. Let
\[
 P_b(n)=\min\{j\ge0:f_b^j(n)<b\},
 \qquad M(b)=\sup_{n\ge0}P_b(n).
\]
These iteration counts are defined for all $n$. Indeed, if $n\ge b$ has
leading digit $d$ and length $h+1$, then
$f_b(n)\le d(b-1)^h<db^h\le n$. In base six we write $f=f_6$, $L=L_6$
and $n_d(Q)$ for the number of occurrences of the digit $d$ in $Q$.
The terminal digit of the orbit of $Q$ is $\tau(Q)=f^{P_6(Q)}(Q)$.
The units digit of the expansion is $Q\bmod6$.
The inventory of $Q$ is the vector of these counts for $d=0,\ldots,5$.
For a word rather than a canonical expansion, the count refers to exactly
the positions specified. The empty word has length zero, value zero and
digit product one. Write $v_p(x)$ for the exponent of the prime $p$ in
a nonzero integer $x$, with $v_p(0)=+\infty$ when needed.

A positive integer is a base-six digit product if and only if it is of
the form $2^a3^e5^c$, with $a,e,c\ge0$. The forward implication follows
from the digit set. For the reverse implication, use digits $2$, $3$ and
$5$ with the stated multiplicities, or use the digit $1$ for the empty
factorisation. A \emph{restricted word} below has digits in one of two
specified alphabets. A restriction on the prime factors of its value is
a separate condition. A transition $Q\to Q'$ always means $Q'=f(Q)$.
We call a pair admitted by a set of necessary conditions for this
equality a candidate transition.

\begin{proposition}[(Classical lower bound)]\label{b6:lower}
The base-six persistence satisfies $M(6)\ge5$.
\end{proposition}

\begin{proof}
Kurz's classical example is $3629=(24445)_6$
\citep[Sections~2 and~3.4]{Kurz2001Persistence}. Its orbit is
\[
 \begin{aligned}
 3629=(24445)_6&\longmapsto640=(2544)_6\longmapsto160=(424)_6\\
              &\longmapsto32=(52)_6\longmapsto10=(14)_6\longmapsto4.
 \end{aligned}
\]
Each intermediate value is at least six, so the count is exactly five.
\end{proof}

Put $A_2=\{1,2,4,5\}$ and $A_3=\{1,3,5\}$.

\begin{lemma}[(Classical alphabet restriction)]\label{b6:alphabets}
If $P_6(n)\ge3$, all digits of $n$ belong to $A_2$ or all belong to $A_3$.
\end{lemma}

\begin{proof}
A zero digit gives $f(n)=0$. A digit $3$ together with a digit $2$ or
$4$ makes $f(n)$ a positive multiple of six, or zero if $n$ also has a
zero digit. In either case $f^2(n)=0$. The remaining possibilities
give the two alphabets. This is the classical split used by
Kurz and by Perez and Styer \citep[Section~3.4]{Kurz2001Persistence}
\citep[Theorem~7]{PerezStyer2015}.
\end{proof}

Define three families of products with restricted canonical expansions:
\begin{align*}
 R_2&=\{2^a5^c:a\ge1,\ c\ge0,\ \text{all digits in }A_2\},\\
 \widetilde R_2&=\{2^a5^c:a\ge0,\ c\ge0,\ \text{all digits in }A_2\},\\
 R_3&=\{9^k5^c:k\ge1,\ c\ge0,\ \text{all digits in }A_3\}.
\end{align*}
The exponents are integers. In particular $\widetilde R_2$ includes
the pure powers of five with digits in $A_2$, including $5^0=1$.
The families also retain any one-digit values admitted by their definitions.

\begin{lemma}[(Prime exponents and parity)]\label{b6:families}
Every positive digit product $Q\ge6$ with a restricted expansion belongs
to $\widetilde R_2\cup R_3$. Such a $Q$ in $\widetilde R_2$ has at least one
even digit. Every $Q$ in $R_3$ ends in $(13)_6$.
\end{lemma}

\begin{proof}
For an expansion in $A_2$, the units digit is nonzero modulo three,
so $Q$ has no factor three. A pure power $5^c$ with an expansion of at
least two odd digits $1,5$ would be $1+2=3\pmod4$. This contradicts
$5^c\equiv1\pmod4$. Thus even the pure powers in the enlarged family
have an even digit when their length is at least two.

An expansion in $A_3$ represents an odd integer. If its value
$3^e5^c$ had $e=0$, the preceding pure-power argument would rule out a
multidigit expansion. Thus $e\ge1$ and the units digit is $3$. The next
digit is odd, so $Q\equiv3+2=1\pmod4$ and $e$ must be even.
The second digit $d\in\{1,3,5\}$ satisfies $3+6d\equiv0\pmod9$,
so $d=1$. This proves the claims.
\end{proof}

\begin{proposition}[(Exact chain criterion)]\label{b6:chains}
If $P_6(N)\ge6$ and $Q_i=f^i(N)$ for $i=1,2,3$, then
\[
P_6(Q_1)\ge5,\qquad P_6(Q_2)\ge4,\qquad P_6(Q_3)\ge3.
\]
Either all three $Q_i$ belong to $R_3$, or
$Q_1\in\widetilde R_2$ and $Q_2,Q_3\in R_2$. Conversely, an exact
chain $Q_1\to Q_2\to Q_3$ in either of these domains with
$P_6(Q_3)\ge3$ lifts to an $N$ with $P_6(N)\ge6$.
\end{proposition}

\begin{proof}
Persistence decreases by one at each step until a digit is reached.
The three products consequently satisfy the hypotheses of
Lemmas~\ref{b6:alphabets} and \ref{b6:families}. From a member of
$\widetilde R_2$ of length at least two, $f$ produces an even digit product
with no factor three. From a member of $R_3$, $f$ produces an odd digit
product divisible by three, because the units digit is $3$. As the next
products are restricted and have at least two digits, the first case
requires $R_2$ and the second requires $R_3$. For the converse, construct
$N$ from the prime factors of $Q_1$ as above. Since $Q_1\ge6$,
its preimage $N$ has at least two digits. The exact chain and
$P_6(Q_3)\ge3$ give $P_6(N)=3+P_6(Q_3)\ge6$.
\end{proof}

In particular the tail condition matters. The exact chain
$640\to160\to32$ has respective persistences $4,3,2$. The conjecture
$M(6)=5$ is equivalent to the absence of the chains in
Proposition~\ref{b6:chains} with tail persistence at least three.
The finite bounds below use the chain criterion within the stated
domains.

\subsection{Forced odd suffixes}
\label{b6:odd-suffixes}

For $t\ge0$ let $\Omega_t$ be the value of the length-$t$ base-six word
with digits in $A_3$ divisible by $3^t$, using the empty word for $t=0$.

\begin{lemma}[(Odd suffix and exponent class)]\label{b6:omega}
The word defining $\Omega_t$ exists and is unique.
For $Q=9^k5^c\in R_3$, put $\mu(Q)=\min(2k,L(Q))$. Its last
$\mu(Q)$ digits give the word of $\Omega_{\mu(Q)}$.
If $L(Q)\ge2k$, the suffix determines a unique residue class for $c$
modulo $4^{k-1}$. Every $Q\in R_3$ other than $9$ has $c$ positive and odd.
\end{lemma}

\begin{proof}
The last $t$ digits of a solution at length $t+1$ are divisible by
$3^t$. Given $\Omega_t$, adjoining a digit $d$ on the left gives
$\Omega_t+d6^t$. Divisibility by $3^{t+1}$ is equivalent to
$\Omega_t/3^t+d2^t\equiv0\pmod3$. The three choices $1,3,5$ cover the
three residues, so the lift is unique. The lower digits of $Q$ give the
claimed word because $3^{\mu(Q)}$ divides both $Q$ and $6^{\mu(Q)}$.

When $L(Q)\ge2k$, the congruence modulo $2^{2k}$ is
$5^c\equiv 9^{-k}\Omega_{2k}\pmod{2^{2k}}$.
The right side is $1\pmod4$ since $\Omega_2=9$ and $9\equiv1\pmod4$.
For every $m\ge1$ one has $v_2(5^m-1)=2+v_2(m)$. This follows by
factoring out $5-1$ for odd $m$ and observing that successive squaring
adds one to the valuation since $5^m+1\equiv2\pmod4$. Thus $5$ has
order $2^{2k-2}$ modulo $2^{2k}$ and generates the subgroup of units
congruent to $1\pmod4$. This also covers the trivial class for $k=1$.

If $Q>9$, the digits before the terminal word $(13)_6$ form a positive
odd value $U=(Q-9)/36=(9^{k-1}5^c-1)/4$.
It follows that $9^{k-1}5^c\equiv5\pmod8$, which requires $c$ odd
and therefore positive.
\end{proof}

The first fourteen digits of the compatible suffixes, listed from the
units position, are
\[
 3,1,5,1,1,1,5,3,3,5,3,5,3,1.
\]
They are obtained by the one-digit recurrence in the proof.

\section{The even classification through ten million digits}\label{sec:pair}

\begin{theorem}[(Finite even classification)]\label{thm:pair}
There are exactly $31$ elements of $R_2$ of base-six length at most
$10^7$. They are listed in Table~\ref{tab:pair}. For $\widetilde R_2$
the same length bound gives exactly $38$ elements. The seven additional
ones are $5^c$ for $c\in\{0,1,2,4,5,8,10\}$.
\end{theorem}

\begin{table}[tb]
\centering
\begin{tabular}{rrr@{\qquad}rrr}
\hline
$a$ & $c$ & $Q=2^a5^c$ & $a$ & $c$ & $Q=2^a5^c$ \\
\hline
$1$ & $0$ & $2$ & $1$ & $4$ & $1\,250$ \\
$2$ & $0$ & $4$ & $6$ & $2$ & $1\,600$ \\
$3$ & $0$ & $8$ & $7$ & $2$ & $3\,200$ \\
$1$ & $1$ & $10$ & $4$ & $4$ & $10\,000$ \\
$4$ & $0$ & $16$ & $11$ & $1$ & $10\,240$ \\
$5$ & $0$ & $32$ & $15$ & $0$ & $32\,768$ \\
$1$ & $2$ & $50$ & $9$ & $3$ & $64\,000$ \\
$6$ & $0$ & $64$ & $7$ & $4$ & $80\,000$ \\
$4$ & $1$ & $80$ & $5$ & $6$ & $500\,000$ \\
$2$ & $2$ & $100$ & $10$ & $4$ & $640\,000$ \\
$5$ & $1$ & $160$ & $1$ & $8$ & $781\,250$ \\
$6$ & $1$ & $320$ & $14$ & $3$ & $2\,048\,000$ \\
$2$ & $3$ & $500$ & $17$ & $2$ & $3\,276\,800$ \\
$9$ & $0$ & $512$ & $27$ & $3$ & $2^{27}5^3$ \\
$7$ & $1$ & $640$ & $31$ & $10$ & $2^{31}5^{10}$ \\
$10$ & $0$ & $1\,024$ & & & \\
\hline
\end{tabular}
\caption{The strict even products of base-six length at most $10^7$.
The last product has $21$ digits.}
\label{tab:pair}
\end{table}

\begin{proof}[(computer-assisted)]
Write $D=10^7$, $\alpha=\log_6 2$ and $\beta=\log_6 5$.
The length condition is precisely $a\alpha+c\beta<D$. The identity
$5^6>6^5$ gives $c<12\,000\,000$ throughout this domain.
For $0\le a\le255$ and $0\le c<64$, direct conversion of all
$16\,384$ products gives the entries in the theorem. For the remaining
columns with $a\le255$, modular multiplication by five visits successive
values of $c$. The historical scan uses the ceiling $12\,000\,000$ for
$1\le a\le255$ and the larger ceiling $1\,200\,000\,000$ for $a=0$.
It retains exactly the products with $24$ permitted low digits. To check these candidates, reduce each independently
modulo $6^{57}$. Since $5^{64}>6^{57}$, all positions tested correspond
to actual digits. The last forbidden digit encountered as a first failure
lies at position $56$ for $1\le a\le255$ and at position $54$ for $a=0$,
numbering from the units digit at position zero. Every candidate with
$c\ge64$ is rejected.

For $a\ge256$, $Q>6^{82}$, so all positions through $81$ are actual
base-six digits. The integer triangle is covered by the search domain
\[
0\le c\le C_*,\qquad 256\le a\le
\min\left(A_*,\left\lfloor\frac{D-c\beta}{\alpha}\right\rfloor+2\right),
\]
where $C_*=11\,132\,829$ and $A_*=25\,849\,627$. A separate check
verifies the column limits used by the program against rational
bounds on $\alpha$ and $\beta$. The padded domain contains
$143\,886\,899\,170\,028$ pairs.

For $j\le80$, $Q\equiv0\pmod{2^j}$. Since $2$ generates the units
modulo $3^j$, choose $u_j$ with $2^{u_j}\equiv5\pmod{3^j}$ and put
$M_j=2\cdot3^{j-1}$. The low $j$ digits are determined by
$t_j=a+u_jc\pmod{M_j}$ via the Chinese remainder theorem. The first digit
is $2$ or $4$. Each admissible $t_j$ has three lifts modulo $M_{j+1}$.
For a fixed suffix $s$ of length $j$, the parity of the next digit $d$
is fixed by $2^{j+1}\mid s+d6^j$. The three lifts give the three distinct
values of $d\pmod 3$ because $2$ generates the group modulo $3^{j+1}$.
Exactly two lifts therefore give $d\in A_2$. Thus the depth-$K$ table
consists of exactly $2^K$ distinct residues and encodes every admissible
low suffix. For each $c$, translate its allowed $a$-interval by $u_Kc$
modulo $M_K$, split at the wrap point if necessary, and look up every
residue in these intervals. The width is less than $M_K$ in both runs,
so inversion gives exactly one exponent $a$ for each returned residue.

Direct modular evaluation checks the low positions $20$ through $39$,
using the overlap at $20,\ldots,K-1$ to check consistency with the table.
It then checks positions $40$ through $79$. Both depth choices in
Table~\ref{tab:pair-computation} give the same two survivors,
$(a,c)=(3\,115\,077,5\,098)$ and $(7\,204\,946,934\,960)$. Direct
exponentiation modulo $6^{82}$ rejects them at positions $80$ and $81$,
respectively. The largest retained product in Table~\ref{tab:pair} has
$21$ digits, and all $38$ products are checked by direct conversion.
\end{proof}

\begin{table}[tb]
\centering
\begin{tabular}{lrrr}
\hline
First table depth $K$ & At depth $K$ & At $40$ digits & At $80$ digits \\
\hline
$26$ & $5\,698\,224\,302$ & $19\,529\,175$ & $2$ \\
$28$ & $2\,532\,567\,312$ & $19\,529\,175$ & $2$ \\
\hline
\end{tabular}
\caption{The two runs with $a\ge256$ in the same padded triangle.
The $40$-digit columns report counts. The two $80$-digit lists agree
as sets. Both runs report zero overlap failures.}
\label{tab:pair-computation}
\end{table}

The two depth choices use the same generator. A fresh run at $K=28$
reproduced the archived counts and the exact final list. An independent
implementation traverses affine congruence classes in a rectangle
covering the domain through $10^6$ digits. It recovers all $38$ products
in that rectangle and gives exactly the same $194\,983$ intermediate
pairs at $40$ digits on its domain shared with the reference generator.
The supplementary material specifies the arithmetic, exact column
checks, and available run records. The computation at $10^7$ digits
leaves open the existence of even restricted products above that length.

\section{A persistence bound for arbitrary inputs}
\label{sec:tower}

For any positive digit product, $f(X)\le 5^{L(X)}$ and
$5^{5867}<6^{5270}$ give the exact length bound
\begin{equation}\label{eq:tower-contraction}
 L(f(X))\le C(L(X)),\qquad
 C(d)=\left\lceil\frac{5270d}{5867}\right\rceil .
\end{equation}
Indeed $f(X)<6^{5270L(X)/5867}\le 6^{C(L(X))}$.
The power comparison and the ceilings in Table~\ref{tab:tower-lengths}
are checked with integers. A zero digit product reaches a one-digit
terminal immediately.

\begin{table}[htbp]
\centering
\caption{Successive applications of the length bound \(C\).}
\label{tab:tower-lengths}
\begin{tabular}{rrrr}
\hline
\(d\) & \(C(d)\) & \(C^2(d)\) & \(C^3(d)\)\\
\hline
\(13\,798\,008\) & \(12\,393\,984\) & \(11\,132\,827\) & \(10\,000\,000\)\\
\(13\,798\,009\) & \(12\,393\,985\) & \(11\,132\,828\) & \(10\,000\,001\)\\
\hline
\end{tabular}
\end{table}

We use an auxiliary bounded computation on the odd side.
With \(D=12\,393\,984\), it gives
\begin{equation}\label{eq:tower-odd-catalogue}
 \{Q\in R_3:L(Q)\le D\}=\{9,45,405,1125\}.
\end{equation}
To cover this length range, write \(Q=3^b5^c\), with \(b\) positive
and even. The inequalities \(3^5>6^3\) and \(5^6>6^5\)
give \(3b<5D\) and \(5c<6D\). For \(m=\min(b,64)\), a candidate with
\(L(Q)\ge m\) has the forced suffix of Lemma~\ref{b6:omega}. Modulo
\(2^m\) this fixes \(c\) in one class modulo \(2^{m-2}\). A separate
exact check covers \(b\le150,\ c<64\), which includes every case
where \(L(Q)<m\). The remaining progressions are tested by exact
modular arithmetic and conversion of the low digits.
The supplement gives the enumeration rules and counts.

Let \(S\) be the subset of the strict even catalogue in
Theorem~\ref{thm:pair} with persistence at least three. Direct iteration
gives
\[
\begin{split}
S=\{&64,100,160,320,500,640,1024,1250,1600,3200,10000,32768,\\
    &64000,80000,781250,2048000,3276800\}.
\end{split}
\]
The bounded inverse calculation over this set gives the following
complete table of sources from \(\widetilde R_2\) with \(c\le13\,798\,008\).

\begin{table}[htbp]
\centering
\caption{Sources \(Q=2^a5^c\in\widetilde R_2\) with \(c\le13\,798\,008\)
whose image belongs to \(S\).}
\label{tab:tower-predecessors}
\begin{tabular}{rl}
\hline
\(f(Q)\) & \(Q\)\\
\hline
\(64\)  & \(10000,\ 64000,\ 80000,\ 390625\)\\
\(160\) & \(640,\ 1250,\ 3125,\ 3200\)\\
\(320\) & \(3276800\)\\
\hline
\end{tabular}
\end{table}

For completeness of Table~\ref{tab:tower-predecessors}, consider a
suffix of \(j\) digits with value \(s\) and digit product \(p\).
If it is part of a source with \(a\ge j\), then \(2^j\mid s\)
and \(p\) divides some element of \(S\).
Starting with the empty suffix \((s,p)=(0,1)\), extend by every
\(d\in A_2\) using \((s+d6^j,pd)\); retain the new suffix when it meets
both tests. The resulting tree has three nodes at depth 60 and
none at depth 61. This proves \(a\le60\) for sources of length at least 61.
For shorter sources the direct enumeration of \(2^a5^c<6^{65}\)
with digits in \(A_2\) yields no value with \(a\ge61\).

For \(0\le a\le60\), the program tests the whole range \(0\le c<130\)
by exact conversion and obtains the nine pairs in the table. For
\(130\le c\le13\,798\,008\), it tests all \(841\,670\,619\) pairs
on twenty low digits. These are actual digits because
\(5^{130}>6^{100}\). For each of the \(379\,732\) passed pairs,
recomputing from the exponents modulo \(6^{100}\) identifies a
digit outside \(A_2\). The largest first forbidden position is 49,
with position 0 the units digit. A separate traversal over exponent
classes gives the same full twenty-digit candidate list on the common
rectangle. Its inventory bound extends the search to \(a\le64\) and it
rejects all \(24\,848\) additional candidates.

\begin{corollary}[(Finite persistence bound)]\label{thm:tower}
Every nonnegative integer \(N\) with \(L(N)\le13\,798\,008\) satisfies
\(P_6(N)\le5\). In particular a counterexample to \(M(6)=5\) would
require at least \(13\,798\,009\) base-six digits.
\end{corollary}

\begin{proof}
Suppose \(P_6(N)\ge6\) and let \(Q_i=f^i(N)\) for \(i=1,2,3\).
All three are positive and have persistence at least \(5,4,3\),
respectively. The two branches in Proposition~\ref{b6:chains}
now apply. By \eqref{eq:tower-contraction}, \(L(Q_1)\le12\,393\,984\)
and \(L(Q_3)\le10^7\).

In the odd branch, \eqref{eq:tower-odd-catalogue} confines \(Q_1\)
to four values. The respective persistences of
\(9,45,405,1125\) are \(1,1,3,3\), so this branch cannot occur.

In the even branch \(Q_3\in S\) by Theorem~\ref{thm:pair}. For
\(Q_i=2^a5^c\) with \(i=1,2\), the exponent \(c\) counts the
digits \(5\) in the preceding term, hence is at most \(L(N)\).
Thus Table~\ref{tab:tower-predecessors} applies to \(Q_2\).
The even sources in that table with persistence at least four
are \(640,1250,3200,10000,64000,80000,3276800\). All seven
are themselves in \(S\), so the table also applies to \(Q_1\),
including the possibility \(a=0\). No row of the table has any
of these seven values as its image. This excludes the even branch
and proves the bound, including inputs whose orbits end at zero.
\end{proof}

The odd cutoff can be reduced to \(10^7\) if one uses the incoming
fibres in Proposition~\ref{b6:incoming}. With this cutoff on \(Q_3\), the
requirement \(P_6(Q_3)\ge3\) leaves only \(405\) and \(1125\).
Both have empty incoming fibres, excluding \(Q_2\).

\section{Extended enumeration and the cost of digit inventories}\label{b6:v15-main}
\begin{theorem}[(Extended even catalogue)]\label{b6:v15-pair}
The same $31$ strict products and $38$ extended products in
Theorem~\ref{thm:pair} form the complete catalogue up to $25\,000\,000$
base-six digits. The same list is complete on the rectangle
$0\le a\le20\,000\,000,\ 0\le c\le40\,000\,000$.
\end{theorem}
\begin{proof}[(computer-assisted)]
Put $s=10^{12}$, $p=386852807234$, $q=898244401703$.
Rational enclosures give $p<s\log_6 2<p+1$ and
$q<s\log_6 5<q+1$. The integer triangle $pa+qc<sD$ covers
the true $D$-digit domain. At $D=9\,999\,999$ this entire
triangle lies in the previously classified ten-million-digit domain
since $a+c<s$. Nested differences with upper bounds $12,18,25$
million therefore cover the extension. For $a\ge256$ the
residue tree of Theorem~\ref{thm:pair} tests exact intervals on each
column, then actual digits through position $79$, numbered from zero.
A fourth piece covers the part of the rectangle outside the last
triangle. The counts at depth 80 are $0,2,6,4$ respectively.
Each remaining pair has a prohibited digit at an index from 80 through 89.
For $a<256$, a direct recurrence in $c$ and an independent
enumeration of exponent classes match the complete lists on the new
strips. The package records the partitions, surviving pairs, independent
checks of coverage and rejection, and the programs. A second complete search uses logarithms to base five and scans rows of $a$ instead. It reproduces all four volumes, all four depth-40 counts and all twelve depth-80 pairs. The 38 retained
products can be tested by direct conversion.
\end{proof}

\begin{corollary}\label{b6:v15-global}
For every nonnegative input with $L_6(N)\le39\,143\,411$,
one has $P_6(N)\le5$.
\end{corollary}
\begin{proof}
Suppose $P_6(N)\ge6$ and write $Q_i=f^i(N)$.
The chain reduction and H handle the odd branch because
$L(Q_1)\le L(N)<10^{16}$; no member of its four-element catalogue
has persistence five. On the even branch the three successive
products have persistence at least $5,4,3$. None can lie in the
38-element catalogue: its maximum persistence is 4, and all its
members of persistence at least three are in $\mathcal H$ of
Proposition~\ref{b6:incoming}. The only members of $\mathcal H$
with a predecessor are $64,160,320$, of persistence three.
None of their possible predecessors is itself an image in the
table of that proposition (all nine belong to $\mathcal H$).
This excludes membership at the first, second or third step.
Write $Q_i=2^{a_i}5^{c_i}$.
Since $c_i\le L(Q_{i-1})\le40\,000\,000$, the rectangle implies
$a_i>20\,000\,000$ at each step. The preceding word of length $d$
uses at least $a_i/2$ non-five digits to supply the factors two,
so $c_i+a_i/2\le d$. With $U=(q+1)/s$, $V=(p+1)/s$,
\[
 L(Q_i)\le\left\lceil Ud-(U/2-V)\,20\,000\,000\right\rceil .
\]
The three ceilings yield $33\,914\,962$, $29\,218\,537$ and
$25\,000\,000$. The last product belongs to the catalogue after all.
\end{proof}

\section{Inverse fibres and positive terminal digits}
\label{sec:fibres}

Lubner and Styer proved that the maximum persistence for a base-six
orbit ending at $1$ or $5$ is one, and conjectured the corresponding
maxima for the other positive terminal digits
\citep[Theorem~2 and Section~3]{LubnerStyer2017}. We obtain all five
maxima by closing a finite set under inverse images within the
positive digit products. The use of inverse images with prescribed
digit multiplicities follows the method of
Brier, Clavier, Gutsche, and Naccache~\citep{BrierClavierGutscheNaccache2021}.

\begin{theorem}[(Positive terminal digits, all lengths)]\label{b6:nz77}
For each $d\in\{1,2,3,4,5\}$, the set of possible first products
$f_6(N)$ for inputs with $\tau(N)=d$ is the corresponding row of
Table~\ref{tab:terminal-products}. The maximum of $P_6(N)$ over
such inputs is, respectively, $1,5,2,5,1$.
\end{theorem}

\begin{table}[tb]
\centering
\small
\begin{tabular}{c@{\quad}l@{\quad}c@{\quad}l}
\hline
$d$ & Digit products terminating at $d$ & Maximum & Input attaining it \\
\hline
$1$ & $1$ & $1$ & $(11)_6$ \\
$2$ & $2,8,16,64,512,1600,10000,$ & $5$ & $(1445555)_6$ \\
    & $64000,80000,390625$ & & \\
$3$ & $3,9,45$ & $2$ & $(133)_6$ \\
$4$ & $4,10,25,32,50,80,100,160,$ & $5$ & $(24445)_6$ \\
    & $640,1250,3125,3200,10240,32768$ & & \\
$5$ & $5$ & $1$ & $(15)_6$ \\
\hline
\end{tabular}
\caption{The $29$ digit products with a positive terminal digit,
the exact maxima for input persistence, and witnesses. Products
in the second column are in decimal.}
\label{tab:terminal-products}
\end{table}

Let $V$ denote the $29$ values in Table~\ref{tab:terminal-products}.
Let $\mathcal H$ denote the set of positive digit products $q<6^{100}$
with zero-free expansions and $P_6(q)\ge3$. The direct enumeration
below gives
\[
\begin{gathered}
\mathcal H=\{64,100,160,320,405,500,625,640,1024,1125,1250,1600,\\
3125,3200,10000,32768,64000,80000,390625,781250,\\
2048000,3276800,9765625\}.
\end{gathered}
\]

\begin{proposition}[(Incoming fibres of the 23 short targets)]\label{b6:incoming}
Among digit products of arbitrary length, the only predecessors of
members of $\mathcal H$ are
\[
\begin{array}{c|l}
q & \{Q\colon f_6(Q)=q,\ Q\text{ is a digit product}\}\\
\hline
64 & \{10000,64000,80000,390625\}\\
160 & \{640,1250,3125,3200\}\\
320 & \{3276800\}.
\end{array}
\]
The remaining twenty fibres are empty.
\end{proposition}

\begin{corollary}\label{b6:no-incoming-3276800}
No digit product has image $3276800$ under $f_6$. The same holds
for the targets $405$ and $1125$.
\end{corollary}

\subsection{Exact reduction of the predecessor search}

A digit-product predecessor $Q$ of a positive target has a zero-free
expansion. In particular, for $Q=2^a3^b5^c$ we have $ab=0$, since a
positive multiple of six has a zero units digit. For a target
$q=2^A3^B5^C$, the multiplicities of the digits $2,3,4,5$ in $Q$
must form one of the inventories
\begin{equation}
I=(A-2j,B,j,C),\qquad 0\le j\le\lfloor A/2\rfloor .
\label{eq:inventory-fibre}
\end{equation}
This follows by equating prime exponents in the digit product.
The digit $1$ has unrestricted multiplicity.

\begin{lemma}[(Inventory valuation bounds)]\label{b6:inventory-valuations}
For each of the $77$ inventories of targets in $V$, the valuations
$v_2$ and $v_3$ of all words of that inventory are at most $42$ and
$6$, respectively. For the $34$ additional inventories of
$\mathcal H\setminus V$, they are at most $64$ and $8$.
\end{lemma}

\begin{proof}
For a fixed inventory $I$ and $p\in\{2,3\}$, start with the empty
suffix. At depth $t$, retain all suffixes of value $S$ divisible
by $p^t$ whose usage does not exceed $I$. For a digit $d$ equal
to $1$ or an available digit greater than $1$, retain the child
$S+d6^t$ exactly when $p^{t+1}\mid S+d6^t$. Divisibility of
a word by $p^t$ of length at least $t$ is equivalent to that of
its $t$ low digits. Every retained suffix can be completed by
putting missing digits on its left, and the valuation of this
completion is at least $t$. At each nonempty suffix that uses
the complete inventory, also compute its full valuation, which
can exceed the depth. Thus the greatest retained depth and
these completed-word valuations give the exact maximum.
The empty suffix of empty inventory admits the completion $1$.

The $222$ trees close at a first empty depth. Recomputing the
children by the recurrence and checking a witnessing word for
each maximum gives the stated bounds. The individual maxima
$U_p(I)$, frontier widths and witnesses are supplied in the
valuation data.
\end{proof}

\begin{lemma}[(Exclusion of long predecessors)]\label{b6:inverse-long}
If a digit product $Q$ maps into $V$, then $L_6(Q)<62$.
If it maps into $\mathcal H\setminus V$, then $L_6(Q)<84$.
\end{lemma}

\begin{proof}
For a given inventory, Lemma~\ref{b6:inventory-valuations} leaves
finitely many multipliers $m=2^a3^b$, with $ab=0$, for
$Q=m5^c$. The exponent $c$ is initially free. Writing $x=c+1$
and comparing against the all-ones word of length $L=L_6(Q)$ gives
\begin{equation}
m5^x=6^L-1+\sum_{(j,d)}5(d-1)6^j ,
\qquad 0\le j<L,
\label{eq:fibre-identity}
\end{equation}
where the sum ranges over the digits greater than $1$ with positions counted
from the units.

The enumeration described in the supplementary section
\emph{Inverse-fibre enumeration} starts with all multisets of
position classes modulo six and all six length classes. It then
alternates two exact refinements. A depth increase fixes the next
low digit and applies the $2$-adic and $3$-adic consequences of
\eqref{eq:fibre-identity}. A period doubling checks every lift of
each position and length class against moduli on which the
right-hand side is determined. In both refinements an actual
solution of sufficient length survives: its exact digit choices
are enumerated, and $x$ simultaneously satisfies each modular
power condition. This invariant holds up to the final depth
$\max(a+20,b+10)$ for every word at least that long.

The multiplier ranges comprise $1444$ pairs $(I,m)$ for $V$
and $1097$ for $\mathcal H\setminus V$. All are covered by
$82$ and $69$ disjoint slices respectively. The recomputation
reaches the final modulus with two states for $V$ and $117$
for $\mathcal H\setminus V$. Every state fails the final
subgroup test given in the supplement. Consequently
$L_6(Q)<\max(a+20,b+10)$ for each multiplier. The
uniform bounds follow from the valuation maxima.
\end{proof}

\subsection{Short enumeration and backward closure}

\begin{proof}[of Theorem~\ref{b6:nz77} and Proposition~\ref{b6:incoming}]
Under $Q<6^{100}$ enumerate $5^c$ by repeated multiplication
starting at $1$. For each power, independently generate the rays
$2^a5^c$ and $3^b5^c$ with $a,b\ge1$, ending each ray at the
cutoff. Unique factorization proves that these rays and the pure
powers cover each possible zero-free positive digit product exactly
once before digit checking. Of $23678$ values tested, $201$ have
zero-free expansions. Compute their orbits by integer division
with remainder by six and digit multiplication, stopping at a
digit. This yields $V$ and $\mathcal H$ as stated.

Lemma~\ref{b6:inverse-long} puts every predecessor of $V$ or
$\mathcal H$ inside that same enumeration. Each predecessor of a
member of $V$ has the same positive terminal digit and thus
belongs to $V$. The five positive terminal digits are themselves
in $V$. Induction along the reversed stopped orbit now puts every
digit product with positive terminal digit in $V$. Conversely each
entry of $V$ has the indicated terminal digit by the computed
orbit. Every positive digit product is realizable as the image of
a multidigit input by taking a word of digits with the prescribed
product and adding $1$ digits as needed. For such an input the
persistence is one plus that of its first product. The witnesses
in the table attain the maxima, and a one-digit input has
persistence zero.

Finally the same short enumeration matches the inventory
\eqref{eq:inventory-fibre} against each of the $23$ targets.
The nine matches are exactly the edges in
Proposition~\ref{b6:incoming}. The corollary follows since its
three targets belong to $\mathcal H$ and have empty fibres.
\end{proof}

\section{Odd products with at most eight non-five digits}
\label{b6:odd-defects-section}

\begin{theorem}[(Odd products with bounded defects)]\label{b6:odd-defects}
The only products $Q=9^k5^c\in R_3$ with at most eight base-six digits
different from $5$ are
\[
 9=(13)_6,\qquad 45=(113)_6,\qquad
 405=(1513)_6,\qquad 1125=(5113)_6.
\]
\end{theorem}

A bound on the number of exceptional digits gives a bound on the
number of maximal constant-digit blocks. Bugeaud and Kaneko
\citep[Remark~4.4]{BugeaudKaneko2018} discuss the adaptation of their
smooth-number results to that block count. The exact classification here
uses the correction to the all-five word, an explicit $2$-adic
estimate, and a finite search with certified exponent cutoffs.

\subsection{Explicit cutoffs}

We use the first estimate of Bugeaud~\citep[Theorem~2]{Bugeaud1999Padic}.
Let $\beta=x/y$ be a rational number in lowest terms with odd $x,y$.
Suppose that $\beta\equiv1\pmod4$ and that $5,\beta$ are
multiplicatively independent. For $c\ge1$, take $p=2$, $g=1$,
$E=2$, and the two positive exponents $c$ and~$1$. The condition
$E>1/(p-1)$ holds with $v_2(5^g-1)=2$, and the second unit
satisfies $v_2(\beta-1)\ge2$. With $\log A_1=\log5$ and
$H=\log A_2\ge\max(\log|x|,\log|y|,2\log2)$ the estimate is
\begin{align}
 v_2(5^c-\beta)
 &\le KH\max\bigl\{\mathcal M(c,H),12\log2,5\bigr\}^{2},
 \label{eq:bugueaud}\\
 \mathcal M(c,H)
 &=\log\left(\frac{c}{H}+\frac{1}{\log5}\right)
     +\log(2\log2)+0.4,\notag\\
 K&=\frac{36.1\log5}{8(\log2)^4}.\notag
\end{align}
All logarithms in this section are natural. In the applications below
$H\ge\log19$. For $c\ge4096$ the maximum in~\eqref{eq:bugueaud}
is bounded above by $\log c$. Indeed, $12\log2=\log4096>5$,
$\exp(0.4)<3/2$, and
\[
 \left(\frac1{\log19}+\frac1{4096\log5}\right)3\log2<1.
\]

First take $k=1$ and $Q>9$. By Lemma~\ref{b6:omega}, $c>0$ is odd.
Write $U=(5^c-1)/4$ and $\ell=L(U)$. The identity $Q=36U+9$
appends $(13)_6$ to the digits of $U$, and $5^c\equiv5\pmod{24}$
makes the units digit of $U$ equal to $1$. Thus at most five
positions of $U$ above the units have a digit other than $5$.
Index those positions by $1\le p_1<\dots<p_s$, starting the units
at position zero, and let $e_i\in\{2,4\}$ be the amount subtracted
from $5$ there. Set $W_r=19+4\sum_{i=1}^r e_i6^{p_i}$.
The digit expansion gives
\[
 5^c+W_s=4\cdot6^\ell,\qquad
 v_2(5^c+W_r)\ge p_{r+1}+3\quad (r<s).
\]
Apply~\eqref{eq:bugueaud} with $\beta=-W_r$, $H=\log W_r$.
Here $W_r\equiv3\pmod4$, which gives $\beta\equiv1\pmod4$
and rules out a dependence with $5$ since any such dependence
would force $W_r$ to be an integral power of $5$.
For $r\ge1$, $W_r<6^{p_r+2}$, whereas $W_0=19$.
Starting with the bound on $p_1+2$, each estimate controls the
height used at the next step. The last valuation is $\ell+2$.
With $\mu=\log5/\log6$, the resulting inequality for $c\ge4096$ is
\begin{equation}
 \mu c<\ell+2\le
 B_s(c):=K^{s+1}(\log6)^s\log19\,(\log c)^{2s+2}.
 \label{eq:repunit-cutoff}
\end{equation}

For $2k\ge14$ and $L(Q)\ge14$, the forced suffix from
Lemma~\ref{b6:omega} has ten non-five digits in its first fourteen
positions. All shorter members of $R_3$ are obtained by enumerating
$9^k5^c<6^{14}$ with integer multiplication and checking their
canonical expansions. This gives the four values in the theorem.
It remains to handle $2\le k\le6$ at length at least~$14$.
For $b=2k$, the suffix has respectively $3,5,6,7,8$ non-five
digits, leaving budgets $5,3,2,1,0$ above it.

In these branches let $V_0$ be $1$ plus the correction to the
all-five word in its first $b$ positions. Let
$V_r=V_0+\sum_{i=1}^r e_i6^{q_i}$ include the next $r$
corrections at $b\le q_1<\cdots<q_s<L(Q)$, where $e_i\in\{2,4\}$.
Then $Q+V_s=6^{L(Q)}$ and $v_2(Q+V_r)\ge q_{r+1}+1$ for $r<s$.
Use $\beta=-V_r/9^k$ in~\eqref{eq:bugueaud}. We have
$V_r\equiv3\pmod4$ from the odd terminal suffix and the corrections
in positions $q_i\ge b$. A dependence with $5$ would force
$V_r/9^k=5^j$ for an integer $j\ge0$, since the reduced denominator
divides $9^k$, again contradicting $V_r\equiv3\pmod4$.
The heights $b\log6$ at $r=0$ and $(q_r+1)\log6$ at $r>0$
bound the logarithms of the absolute numerator and denominator
before reduction and exceed $\log19$. The successive valuation bounds
therefore give
\begin{equation}
 \mu c<L(Q)\le
 D_{k,s}(c):=2k(K\log6)^{s+1}(\log c)^{2s+2}
 \quad(c\ge4096).
 \label{eq:q-cutoff}
\end{equation}

Both majorants increase with $s$ for $c\ge4096$. For a fixed
budget their ratios to $c$ decrease when $\log c>2s+2$.
For each cutoff $C$ in Table~\ref{tab:odd-cutoffs}, rational
interval arithmetic proves $\log C>2s+2$ and that the applicable
majorant at $C$ is strictly below $\mu C$. Thus the range
$c\ge C$ contains no solution with the given budget. The finite
search includes the endpoint $C$ and covers the smaller exponents.

\subsection{Finite residue trees}

A node records the allowed low $p$ digits of $U$ or $Q$, the
least nonnegative representative $r$ of the corresponding class
of $c$, and the remaining budget. A child refines this class by
one base-six digit. For $U$, at depth $p\ge1$ the period is
$P_p=2\cdot6^{p-1}$, with the initial class $c\equiv1\pmod2$.
Its six lifts run through the six next digits. For $Q$ with
$k\ge2$, start with the unique class at depth $2k$ of period
$4^{k-1}$ from Lemma~\ref{b6:omega}. The first lift doubles the
period and exactly one of the two next digits is odd. At
$p\ge2k+1$, the period is $2^{p-2}3^{p-2k-1}$ and each class
has six lifts giving the six possible digits. These periods follow
from the orders of $5$ modulo the corresponding powers of $2$
and $3$. The supplement gives the derivation and the exact traversal.

At each depth discard representatives above $C$, retain a digit
$5$ at no cost, and retain $1,3$ at unit cost when the remaining
budget permits. Before lifting a class, test its smallest
representative for termination. Distinct exponents in one class
have equal residues modulo $6^p$, and the corresponding positive
values increase strictly with $c$. Thus only the smallest
representative can have its full expansion at this depth.
Short words below the starting depth have already been checked.
Once a class becomes a singleton within the cutoff, the procedure
either reaches the end of its expansion or finds a forbidden digit
or an exceeded budget. The independent traversal and its certificate
record all eleven complete cases.

\begin{table}[tbp]
\centering
\caption{Exact searches for the odd defect bound. For $U$ the
units digit is exempt. For $Q$ the free budget starts above the
length-$2k$ forced suffix. The search uses $0\le c\le C$.}
\label{tab:odd-cutoffs}
\begin{tabular}{lrrrl}
\hline
Branch & Free budget & Cutoff $C$ & Nodes & Exponents $c$ \\
\hline
$U$ & 0 & $9\cdot10^3$ & 6 & $1,3$ \\
$U$ & 1 & $2\cdot10^9$ & 156 & $1,3$ \\
$U$ & 2 & $5\cdot10^{14}$ & 4,584 & $1,3$ \\
$U$ & 3 & $5\cdot10^{20}$ & 160,104 & $1,3$ \\
$U$ & 4 & $9\cdot10^{26}$ & 5,927,391 & $1,3$ \\
$U$ & 5 & $3\cdot10^{33}$ & 232,552,981 & $1,3$ \\
$Q$, $k=2$ & 5 & $8\cdot10^{33}$ & 17,321,444 & $1$ \\
$Q$, $k=3$ & 3 & $3\cdot10^{21}$ & 12,003 & --- \\
$Q$, $k=4$ & 2 & $4\cdot10^{15}$ & 3,852 & --- \\
$Q$, $k=5$ & 1 & $2\cdot10^{10}$ & 123 & --- \\
$Q$, $k=6$ & 0 & $2\cdot10^5$ & 6 & --- \\
\hline
\end{tabular}
\end{table}

For $k=1$, the two exponents in the search join $c=0$ to give
$9,45,1125$. For $k=2$, $c=1$ gives $405$. The table and the
short-word check exhaust the remaining cases and prove
Theorem~\ref{b6:odd-defects}.

\begin{corollary}[(Odd transitions and repunits)]\label{b6:odd-defect-cor}
If $Q,f(Q)\in R_3$, then $Q$ has at least eleven digits different
from $5$. If $c\ge1$, $c\notin\{1,3\}$ and $(5^c-1)/4$ uses
only $1,5$ in base six, it has at least eleven digits equal to~$1$.
\end{corollary}

\begin{proof}
The images of the four values in Theorem~\ref{b6:odd-defects}
are $3,3,15,15$. For a transition inside $R_3$, let
$m=n_1(Q)+n_3(Q)\ge9$. Then $n_3(Q)$ is positive and even.
For $k\ge2$, the forced suffix $(1513)_6$ supplies two ones
since the short words have been excluded. For $k=1$, one comes
from the units of $U$ and one from $(13)_6$. Also $c>0$, so
reducing the digit sum modulo $5$ gives $m+2n_3(Q)\equiv0\pmod5$.
For $m=9,10$, the only even values in the admissible range
would respectively be $8,10$, contradicting $n_1(Q)\ge2$.
For the second assertion, $U$ is odd, forcing $c$ odd from
$v_2(5^c-1)=2+v_2(c)$. Apply the theorem to $Q=36U+9$ to
get $n_1(U)\ge7$. Since $U\equiv1\pmod5$, also
$n_1(U)\equiv1\pmod5$, giving the stated lower bound.
\end{proof}

\begin{corollary}[(Small successor exponents)]\label{b6:odd-small-k}
If $Q=9^k5^c\in R_3$ and $f(Q)=9^{k'}5^{c'}\in R_3$, then
$k'=1$ implies $k\le4$, and $k'=2$ implies $k\le6$.
\end{corollary}

\begin{proof}
We have $n_3(Q)=2k'$. The words of $\Omega_9$ and $\Omega_{13}$
contain three and five digits $3$, respectively. Lemma~\ref{b6:omega}
therefore rules out $k\ge5$ at $L(Q)\ge9$ in the first case and
$k\ge7$ at $L(Q)\ge13$ in the second. Below these lengths the
same lemma forces $Q=\Omega_{L(Q)}$. The respective valuations
$v_3(\Omega_t)$ for $t=1,\dots,12$ are
\[
 1,2,3,4,5,6,8,9,9,11,11,15.
\]
None of the first eight is at least ten, and none of the first
twelve is even and at least fourteen.
\end{proof}

\section{Even sources of weight three}\label{sec:even-weight-three}

For a word on $A_2$, its even weight is $w_2=n_2+2n_4$.
For a restricted source $Q=2^a5^c$ this equals the exponent
$a'$ of $2$ in $f(Q)=2^{a'}5^{c'}$.

\begin{lemma}[(Shortest suffixes of minimum weight)]\label{b6:pair-minimum}
For words of lengths $j=1,2,3,4,5$ on $A_2$ that are divisible
by $2^j$, the minimum weights are $1,1,2,2,3$, respectively.
The length-five minimizers are listed in Table~\ref{tab:pair-minima}.
A positive word of weight at most two and length at least five has
$2$-adic valuation at most four. For lengths at most four and
weight at most two, the maximum valuation is six, attained at
$(1252)_6=320$.
\end{lemma}

\begin{proof}
Start with the empty suffix of value zero and weight zero. At step
$j$ prepend each $d\in A_2$, add $d6^j$ to the value and add
$\mathbf 1_{d=2}+2\mathbf 1_{d=4}$ to the weight. Retain the
result if it is divisible by $2^{j+1}$. This visits each
qualifying suffix because the value added at position $j$ is
a multiple of $2^j$. Minimizing through length five gives the
table. For lengths at most four, repeat without divisibility
pruning, restrict the weight to at most two, and check the
valuations. A word of length at least five divisible by $32$
would have one of the qualifying five-digit suffixes and
would therefore have weight at least three. Both small
enumerations can be replayed from the referee material.
\end{proof}

\begin{table}[tbp]
\centering
\caption{Minimum weights of admissible short suffixes. Words are written in base six.}
\label{tab:pair-minima}
\begin{tabular}{ccl}
\hline
Length $j$ & Minimum weight & Length-five minimizers \\
\hline
1 & 1 & \\
2 & 1 & \\
3 & 2 & \\
4 & 2 & \\
5 & 3 & $11412,15412,21252,25252,51412,55412$ \\
\hline
\end{tabular}
\end{table}

\begin{theorem}[(Two suffixes at weight three)]\label{b6:pair-rigidity}
Let $7\le t\le L$. A length-$L$ word on $A_2$ of weight three
whose value is divisible by $2^t$ has one of exactly two possible
suffixes of length $t-2$. At $t=7$ they are $15412$ and $21252$.
For each $t\ge7$, obtain the two suffixes for $t+1$ by taking
each suffix of value $s$ and length $m=t-2$ and prepending
the unique $d\in\{1,5\}$ with
\[
  s+d6^m+7\cdot6^{m+1}\equiv0\pmod{2^{t+1}}.
\]
For $t=L$ there are exactly eight words, formed by placing any
ordered pair from $\{1,5\}^2$ before either suffix.
\end{theorem}

\begin{proof}
For $t=7$ the five low digits spend the entire weight budget,
so the two digits directly above them are in $\{1,5\}$.
Modulo $128$ the contribution of that pair is $7\cdot6^5
\equiv32$. The six values in Table~\ref{tab:pair-minima}
give residues $0,96,96,64,64,32$ modulo $128$, leaving the two
stated seeds. At general $t$, the two positions above a
length-$(t-2)$ suffix give the same contribution
$7\cdot6^{t-2}$ modulo $2^t$, independently of the two digits.
All higher positions contribute zero modulo $2^t$.
Thus the condition is $2^t\mid s+7\cdot6^m$. The change when
prepending $d$ to the suffix and passing to the next
congruence is $(d+35)6^m$. For $d=1,5$ its valuations are
$t,t+1$, respectively, so exactly one choice lifts. Every
qualifying word at the next depth descends from a qualifying
suffix at this depth. The two upper positions remain free
when $t=L$, giving the eight words. For $L>t$, any further
leading digits in $\{1,5\}$ preserve the weight and divisibility.
\end{proof}

\begin{corollary}[(A necessary condition on actual products)]\label{b6:pair-classes}
Suppose $Q=2^a5^c$ has digits in $A_2$, its image has $a'=3$,
and $t=\min(a,L(Q))\ge7$. At fixed $a,t$, $c$ belongs to one
of two distinct classes modulo $2\cdot3^{t-3}$. For $a=t=7$
these are $34$ and $116$ modulo $162$. The number of actual
sources is at most eight at any fixed length $L(Q)\ge7$
in the region $a\ge L(Q)$.
\end{corollary}

\begin{proof}
Write $m=t-2$ and let $s$ be either suffix value. Reduction
of $Q\equiv s\pmod{6^m}$ gives $5^c\equiv s2^{-a}
\pmod{3^m}$. Each $s$ is prime to $3$ and $5$ generates
the units modulo $3^m$. Indeed, it has order two modulo
$3$ and $v_3(5^2-1)=1$, so cubing raises the valuation
by one at each step. The two suffix residues modulo $3^m$
are distinct because both suffixes vanish modulo $2^m$
and are distinct values less than $6^m$. For $a=t=7$,
direct modular exponentiation gives the stated classes.
The eight-word count from Theorem~\ref{b6:pair-rigidity}
bounds the number of actual sources, which must also have
the specified prime factors.
\end{proof}

\section{A suffix and inventory test}\label{sec:suffix-relaxation}

For $Q=2^a$ and $Q'=2^{a'}$, with $a,a'\ge1$, the depth-$h$ test
uses the actual length $L(Q)$ and lowest $h$ digits of $Q$.
It accepts the pair if those digits can be completed to a word
$w$ of length $L(Q)$ on $\{1,2,4\}$ with
\[
    n_2(w)+2n_4(w)=a',\qquad
    \sum_j d_j(w)\equiv Q\pmod5.
\]
A true transition between such powers satisfies the test for
$h\le L(Q)$, since $6\equiv1\pmod5$. The equalities imposed
concern the candidate inventory and its digit sum. The value of
the completed word is otherwise unconstrained. Spurious
solutions in a different modular filtering problem were
analyzed by Dimitrov and Howe~\citep[Lemma~3.1]{DimitrovHowe2025Powers}.

\begin{theorem}[(False chains at fixed and logarithmic depths)]
\label{b6:suffix-obstruction}
For every $r\ge2$ and $h\ge2$ there are chains of $r$ genuine powers
of two with arbitrarily large terms for which every consecutive pair
passes the depth-$h$ test, while every asserted digit-product edge
is false. The terms share a true suffix of length $h$ on $\{1,2\}$.
For a choice of these chains with $L=L(Q_1)$ and $r$ fixed,
\[
 L=\Theta_r(h3^h),\qquad
 h=\log_3 L-\log_3\log_3 L+O_r(1)\qquad(h\longrightarrow\infty).
\]
In particular, for each fixed $0<\epsilon<1$, the same chains pass
the test at depth $\lfloor(1-\epsilon)\log_3 L\rfloor$ for
all sufficiently large $h$.
\end{theorem}

\begin{proof}
Construct the length-$h$ word $S_h$ on $\{1,2\}$ divisible
by $2^h$, starting with units digit $2$. At each step, the
next divisibility congruence determines the parity of the digit
prepended. Choose $d\in\{0,3\}$ so that
$S^*=S_h+d6^h\equiv0\pmod{2^{h+1}}$. Since $S^*$ is prime
to $3$, the order $T=2\cdot3^h$ of $2$ modulo $3^{h+1}$
gives an $A\in[0,T)$ with $2^A\equiv S^*\pmod{3^{h+1}}$.
The order follows by cubing as above, using $v_3(2^2-1)=1$.
For an integer $n\ge4h+10$ set
\[
 a_i=A+2^{r-i}Tn,\qquad Q_i=2^{a_i}\quad (1\le i\le r).
\]
All $a_i>h+1$, so $Q_i\equiv S^*\pmod{6^{h+1}}$.
The inequalities $2^8>6^3$ and $2<6$ give
$3a_i/8<L(Q_i)\le a_i+1$ and hence $L(Q_i)>h+1$.
The digit $d$ is therefore an actual interior digit. It gives
$f(Q_i)=0$ if $d=0$ and $3\mid f(Q_i)$ if $d=3$, so the
actual product cannot equal the next power of two.

For a proposed edge write $a=a_i$, $a'=a_{i+1}=(a+A)/2$ and
$L_i=L(Q_i)$. Suppose that $q\le\lfloor a/16\rfloor$
positions have been specified with digits in $\{1,2,4\}$ of
total weight $b$. Write $R=L_i-q$ and $W=a'-b$. An inventory
of the $R$ free positions with $z$ fours requires $W-2z$ twos
and $R-W+z$ ones. These counts are nonnegative just when
\begin{equation}
 \max(0,W-R)\le z\le\lfloor W/2\rfloor .
 \label{eq:free-inventories}
\end{equation}
The free digits sum to $R+W+z$, so the sum condition imposes
one class of $z$ modulo $5$. We have $a\ge2Tn\ge648$ and
$A<a/36$ for $i<r$. Since $b\le2q$ and $L_i>3a/8$,
\[
 W\ge3a/8,\qquad R-W/2>3a/8-a/16-37a/144=a/18.
\]
If $W\le R$, the interval~\eqref{eq:free-inventories} has
$\lfloor W/2\rfloor+1$ integers. If $W>R$, it has
$R-\lceil W/2\rceil+1$. In either case there are at least ten,
so at least two belong to the required congruence class.
For $q=h$, the length-$h$ suffix supplies the specified
digits and $h\le\lfloor a/16\rfloor$. Each feasible inventory
fills all free positions with nonzero digits and yields a
completion.

Increasing $n$ fixes the depth and makes the terms arbitrarily
large. Taking $n=4h+10$ instead gives $L=\Theta_r(h3^h)$.
Taking logarithms yields the stated depth formula. Each completing
word still qualifies when fewer digits are observed.
\end{proof}

For example, $h=r=2$, with $n=18$, gives $Q=2^{651}$ and
$Q'=2^{327}$. The source has $252$ digits and ends in
$012$ as a length-three suffix, so $f(Q)=0$.
The two inventories $(n_1,n_2,n_4)=(4,169,79)$ and
$(9,159,84)$ have the required length, weight and digit sum
modulo $5$ and can both accommodate the two observed digits.

\begin{corollary}[(Conditional margin for arbitrary observations)]
\label{b6:observation-margin}
For any edge in the construction, specify up to
$\lfloor a_i/16\rfloor$ positions of $Q_i$, including any
retained suffix positions in that count. If the specified
digits are in $\{1,2,4\}$, at least two inventories on this
alphabet satisfy the same length, successor and digit-sum
conditions.
\end{corollary}

\begin{proof}
Use the distinct choices of $z$ in~\eqref{eq:free-inventories}
for the specified positions. The argument depends only on their
count, weights and digit sum, so the free positions can be
filled independently of where the observations occurred.
\end{proof}

\section{Computation and remaining problem}
\label{sec:remaining}
Table~\ref{tab:computation-scope} records the scopes of the
exhaustive calculations. The technical appendices give
the residue-sieve invariants, range and overflow checks, and details of
the long fibre and exponent-tree verifications. The referee package
provides the programs, inputs, complete surviving sets where retained,
and recorded executions. The mathematical reductions state the
conditions under which the finite calculations give the claims.
\begin{table}[tbp]
\caption{Finite calculations and their roles in the proofs.}
\label{tab:computation-scope}
\centering\small
\newcolumntype{P}[1]{>{\raggedright\arraybackslash}p{#1}}
\begin{tabular}{@{}P{.25\linewidth}P{.37\linewidth}P{.29\linewidth}@{}}
\toprule
Calculation & Coverage & Check \\
\midrule
Even classification & All columns of the length triangle through
$10^7$ digits & Two table depths with the same generator.
Independent check through $10^6$ digits. \\
Bounded odd classification & $R_3$ through $12\,393\,984$ digits &
Exact suffix sieve and complete checks of survivors. \\
Bounded predecessors & Seventeen target products. Searches through
$a=60$ and $a=64$ with $c\le13\,798\,008$ & Same $379\,732$
intermediate pairs in the common domain. Each search finishes
all its candidates. \\
All-length inverse fibres & $151$ finite slices from $111$ distinct
inventories & Complete frontier and final modular checks. \\
Odd defect theorem & Eleven bounded exponent cases, with the separate
short-product check & Rational cutoff verification and an independent
exhaustive traversal. \\
Even suffix rigidity & Short words used as bases of induction &
Exact enumeration and direct digit tests. \\
\bottomrule
\end{tabular}
\end{table}

The extended even catalogue and the fibre conditions exclude every
counterexample through $39\,143\,411$ input digits. An input exceeding
this threshold and terminating at zero remains necessary. The obstructions to the suffix-and-inventory test show why that
test alone does not settle the remaining problem.

\begin{proposition}[(Fibres of zero-terminal targets)]\label{b6:zero-target-fibres}
Let $\mathcal S=\{0\}\cup\{2^a3^b5^c:a,b,c\ge0\}$, the set of all
base-six digit products. The conjecture $M(6)=5$ is equivalent to the
assertion that every $T\in\mathcal S$ with $P_6(T)=4$ and $\tau(T)=0$
has empty incoming fibre $\{Q\in\mathcal S:f(Q)=T\}$.
\end{proposition}

\begin{proof}
If $Q$ belongs to such a fibre, then $P_6(Q)=5$. Since $Q$ is a digit
product, there exists an $N$ with $f(N)=Q$. This $N$ has persistence
six. Conversely, suppose $P_6(N)=r\ge6$. Theorem~\ref{b6:nz77}
gives $\tau(N)=0$. The digit product $Q=f^{r-5}(N)$ has persistence
five, and $T=f(Q)$ has persistence four and terminal digit zero.
Thus $Q$ belongs to the incoming fibre of $T$ in $\mathcal S$.
Proposition~\ref{b6:lower} supplies the lower bound $M(6)\ge5$.
\end{proof}

Alexandre Lanier proposed coupling the number $m$ of digits equal
to five in a source with the exponent of five in its image. He
selected $8\cdot5^m$ and $9\cdot5^m$ as even and odd cases to study.
The fibre condition in Proposition~\ref{b6:zero-target-fibres}
ranges over all eligible targets. The technical appendices give
two exclusions, valid at every length, for particular even source
forms leading to $8\cdot5^m$.

A further observation of Alexandre Lanier concerns the odd branch.
Write $Q_i=f^i(N)$ and $D=L(Q_2)$ for a hypothetical odd chain
with $P_6(N)\ge6$. The classification H and the empty incoming fibres of $405$ and $1125$
give $L(Q_3)>10^{16}$. The extended odd-exponent certificate gives
the following two-word conclusion:
\[
  10^{16}<D<2^{524283}
  \quad\Longrightarrow\quad
  \max\{n_3(Q_1),n_3(Q_2)\}<\log_2D+19.16 .
\]
Both $Q_1$ and $Q_2$ therefore contain a consecutive block on
$\{1,5\}$ longer than $10^{14}$ digits. The previously audited
certificate G gave this simultaneous conclusion up to $2^{149995}$.
For $D\ge2^{524283}$, Chim's estimate
\citep[Theorem~2.1]{Chim2025} still guarantees such a block in at
least one of the two words. The appendices give the original
argument and the extension at precisions $2^{19}$ and $2^{20}$.
The block need not be constant or periodic. A separate application
of Chim at the prime five bounds repetitions in four specified
periodic source forms; combined with certificate H, it excludes all
repetition counts for the bounded periods stated in the appendices.
These restricted source exclusions do not change the finite input
bound or resolve the general zero-terminal problem.

\paragraph{Bounds for descriptions and output weight.}
Let a canonical restricted product be a head, $q$ whole copies of a block,
and a tail of lengths $h,p,s$ (the repeated segment has length $N=pq$).
With $T=p+h+s$, the appendices prove $N<1286T$ for positive
$\{2,3,5\}$-smooth integers with nonzero last digit.
Thus an $R_3$ source outside the four exceptions of H has
$T\ge 7\,770\,007\,770\,008$. Large blocks of ones and fives can
still have arbitrary internal order. A sufficient open hypothesis is
$n_3(Q)\ge920000\ln L(Q)$ for every $Q\in R_3$ beyond H. In a
dangerous odd chain the large-block estimate gives a smaller count for
at least one of $Q_1,Q_2$ in the applicable range; H and the two empty
fibres cover its lower boundary. This is a conditional reduction.

For a specified positive target $U$, let $m=2\Omega(U)+1$, where
$\Omega$ counts prime factors with multiplicity. Every positive
digit product $Q$ with $f(Q)=U$ has length less than
$(12\cdot10^{16}m)^{2m}$ (Appendix~S8). Thus the incoming fibre is
effectively decidable target by target; the sizes of the possible
zero-terminal targets are unbounded in the present argument.

\paragraph{A restriction on the order of ones and fives.}
Consider a source $Q=(B31513)_6=81\cdot5^{5+8t}$, $t\ge0$,
whose prefix $B$ is a word on $\{1,5\}$ with $n_1(B)\ge7$.
Write $J(B)$ for its number of changes between successive digits.
Then $J(B)\ge23$, so $B$ has at least $24$ maximal constant runs,
regardless of their lengths. The exact image is
$f(Q)=9\cdot5^{n_5(B)+1}$. The lower bound comes from compatible
signed-digit congruences at widths $24,30,60$. All $220\,431\,021$
final lifts at threshold $J(B)\le22$ are excluded.
The existence of a source with $J(B)=23$ is open.

\clearpage
\appendix
\section*{Technical appendices}
\addcontentsline{toc}{section}{Technical appendices}
\setcounter{section}{0}
\setcounter{theorem}{0}
\setcounter{equation}{0}
\setcounter{table}{0}
\renewcommand{\thesection}{S\arabic{section}}
\renewcommand{\thesubsection}{\thesection.\arabic{subsection}}
\renewcommand{\thesubsubsection}{\thesubsection.\arabic{subsubsection}}
\renewcommand{\theequation}{\thesection.\arabic{equation}}
\renewcommand{\thetable}{\thesection.\arabic{table}}
\renewcommand{\thetheorem}{S\arabic{theorem}}
\renewcommand{\theHsection}{supp.\arabic{section}}
\renewcommand{\theHtheorem}{supp.\arabic{theorem}}
\renewcommand{\theHequation}{supp.\arabic{section}.\arabic{equation}}
\renewcommand{\theHtable}{supp.\arabic{section}.\arabic{table}}
These appendices give certificate details and further proofs.
We use the notation of the main text. In particular $f=f_6$ is the digit-product
map, $L=L_6$ is length, and $A_2=\{1,2,4,5\}$ and $A_3=\{1,3,5\}$
are the restricted alphabets. The set $R_2$ consists of the products
$2^a5^c$ with $a\ge1,c\ge0$ and digits in $A_2$. The set $\widetilde R_2$
includes $a=0$. The set $R_3$ consists of the products $9^k5^c$ with
$k\ge1,c\ge0$ and digits in $A_3$. All exponents are integers.
\section{Certificate of the finite even classification}\label{sec:supp-pair}

\subsection{Exact column limits}

The large-exponent generator uses a padded triangle. For $D=10^7$, put
$\alpha=\log(2)/\log(6)$, $\beta=\log(5)/\log(6)$ and
\[
 h(c)=\min\left(A_*,\left\lfloor\frac{D-c\beta}{\alpha}\right\rfloor+2\right),
 \qquad C_*=11\,132\,829,\quad A_*=25\,849\,627.
\]
The required domain is $a\ge256$, $c\ge0$, $a\alpha+c\beta<D$.
To certify that the column limits used in the code cover this domain,
first enclose $\log x$, for $x=2,5,6$, by its first $180$ terms in
\[
 \log x=2\sum_{j\ge0}\frac{z^{2j+1}}{2j+1},\qquad z=(x-1)/(x+1).
\]
The remaining terms sum to at most $2z^{361}/(361(1-z^2))$.
Division of the lower and upper rational bounds followed by outward
rounding gives the enclosing endpoints below on a grid of spacing $10^{-22}$.
\[
\begin{array}{c|rr}
 &\text{lower numerator}&\text{upper numerator}\\\hline
 \alpha & 3868528072345415868702 & 3868528072345415868703\\
 \beta  & 8982444017039271730732 & 8982444017039271730733
\end{array}
\]
The check computes
$C_* =\lfloor D/\beta\rfloor+2$ and $A_*=\lfloor D/\alpha\rfloor+2$
as in the search code. The rational lower endpoints certify
$(C_*+1)\beta>D$ and $(A_*+1)\alpha>D$.
For each $0\le c\le C_*$ where the computed column ends at
$h=h(c)\ge256$, the rational inequalities certify
\[
 (h-2)\alpha+c\beta\le D<(h-1)\alpha+c\beta.
\]
For a computed empty column they certify $256\alpha+c\beta\ge D$.
These tests use signed $128$-bit arithmetic after multiplying by
$10^{22}$. All compared integer magnitudes are less than $10^{31}$.
They also give $11\,132\,719$ nonempty padded columns and
$143\,886\,899\,170\,028$ total pairs, matching the historical logs.
The column check certifies coverage of the length boundary. The
candidate-search procedure below establishes the separate digit tests.

\subsection{Congruence tree and digit arithmetic}

For $j\ge1$, the order of $2$ modulo $3^j$ is $M_j=2\cdot3^{j-1}$.
Indeed, an exponent giving residue $1$ must be even, and
$v_3(4^e-1)=1+v_3(e)$ for $e\ge1$ by the binomial lifting identity.
At depth one the residues $t=0,1$ correspond to the suffixes $4,2$.
For each state $(j,t,s)$ the associated suffix value satisfies
$s\equiv0\pmod{2^j}$ and $s\equiv2^t\pmod{3^j}$.
The three exponents $t+iM_j$ for $0\le i<3$ give distinct residues
modulo $3^{j+1}$, each reducing to $s$ modulo $3^j$.
For the lift $t'$ the additional digit is determined by
\[
 d\equiv -s/2^j\pmod2,\qquad
 d\equiv 2^{-j}(2^{t'}-s)/3^j\pmod3.
\]
In the second congruence one may compute $2^{t'}-s$ modulo $3^{j+1}$
then divide the resulting multiple of $3^j$. The next digit is in
$A_2=\{1,2,4,5\}$ precisely when its residue modulo three is nonzero.
The code stores the suffix modulo $3^K$ and modulo $2^{64}$.
Only bit $j<K$ of the latter is used. Unsigned wraparound there preserves
that bit. The recursion checks subtree sizes and the sorted table is
checked for duplicates and entries outside its modulus.

With $a\ge256$, the $m$ low digits for $m=40,80$ can be evaluated by
\[
 w=2^{-m}(2^a5^c)\bmod3^m,
 \qquad Q\bmod6^m=2^m w,
\]
where $w$ is chosen in $[0,3^m)$. Put $r=m/2$ and write $w=q3^r+s$
with $0\le s<3^r$. The integer containing positions $r$ through $m-1$
is then
\[
 \left\lfloor\frac{2^rw}{3^r}\right\rfloor
 =2^rq+\left\lfloor\frac{2^rs}{3^r}\right\rfloor.
\]
Powers are held as residues and the products modulo $3^{40}$ use
$128$-bit intermediates since $3^{40}<2^{64}$. The table of successive
powers of two modulo $3^{40}$ doubles only when the result is below the
modulus and otherwise subtracts the complementary residue, avoiding
unsigned overflow. Modulo $3^{80}$, double-and-add multiplication keeps
all operands below $3^{80}$ and each sum below $2\cdot3^{80}<2^{128}$.
The shift in the block-extraction formula fits within $64$ bits for $m=40$
and within $128$ bits for $m=80$. The inverse of $2^m$ is checked by
multiplication in the corresponding residue ring. The large-exponent
runs report no disagreement on the positions shared by the tree and
the direct calculation. All checks use genuine digits since
$2^{256}>6^{82}$.

\subsection{Positive and negative certificates}

The low-exponent scan visits each pair $0\le a\le255$, $0\le c<64$
by direct integer conversion. For the large $c$ range it initializes
each block at $2^a5^c\bmod6^{24}$ and updates by one multiplication by
five per step. The alphabet test uses four consecutive blocks of six
digits each. The product of any two residues modulo $6^{24}$ fits in the
unsigned $128$-bit multiplication used by the scan. All $24$ checked
digits are present, since $5^{64}>6^{57}$. Exact power tests on the
resulting candidate files give the following counts. Positions are
zero based from the units digit.
\[
\begin{array}{c|r|r|r|r}
 a\text{ range} & \text{upper }c & \text{pairs at }c\ge64 &
       \text{at }24\text{ digits} & \text{last first failure}\\\hline
 1,\ldots,255 & 12\,000\,000 &3\,059\,983\,935 &272\,459 &56\\
 0 &1\,200\,000\,000 &1\,199\,999\,937 &107\,526 &54
\end{array}
\]
The upper $c$ limit $12\,000\,000$ already covers both cases for the
stated length theorem by $5^6>6^5$. Two pairs pass the $80$-digit test
in the large-exponent branch. Independent modular powers modulo
$6^{82}$ give forbidden digits at positions $80$ and $81$ for
$(3\,115\,077,5\,098)$ and $(7\,204\,946,934\,960)$, respectively.
The package supplies these lists, the generating programs and logs,
and machine-readable positive results. Direct integer conversion of
the listed positive results checks both membership and length.

\subsection{Independent finite cross-check}

The independent generator uses a rectangle instead of a sorted suffix
table. For the check at $D=10^6$ the rectangle is
$0\le a\le 2\,585\,000$, $0\le c\le1\,113\,300$.
It covers the length bound by the integer inequalities
$2^{2585}>6^{1000}$ and $5^{11133}>6^{10000}$. For $a\ge256$ a
state $(j,t)$ is counted by
\[
 \sum_{c=0}^{C}\left(\left\lfloor\frac{A+u_jc-t}{M_j}\right\rfloor
 -\left\lfloor\frac{255+u_jc-t}{M_j}\right\rfloor\right),
\]
where $A,C$ are the rectangular ceilings. The implementation computes
this count using Euclidean divisions, discards empty classes and
explicitly enumerates the lattice points of a class once its count is
at most four. The emitted count is checked against the exact formula.
The $a<256$ branch is scanned separately and checks complete expansions
whenever the shorter windows are not guaranteed to consist of actual
digits. Each emitted candidate is then examined by exact modular
arithmetic. The $390\,195$ candidates at $40$ digits in the rectangle
include precisely the $194\,983$ candidates obtained by the sorted-table
code on the shared domain. The sets are compared element by element.
Both outputs at $80$ digits are empty. The complete expansions give
all $38$ products listed in the article. The independent enumeration
covers $10^6$ digits, while the $10^7$-digit search uses the sorted-table
generator.

\subsection{Run records and verification domains}

The two historical large-exponent runs used $K=26$ and $K=28$. A fresh
run at $K=28$ on three OpenMP threads reproduced the table and filter
counts, zero overlap failures, and the exact two final pairs in
$144$ seconds of wall time. We separately repeated the rational column
check over all $11\,132\,830$ values of $c$, the scans for $a\le255$,
and the modular rejection of all saved candidates. The $K=26$ counts
are from the historical run. Equality at $40$ digits between the two
large runs is a comparison of totals. Equality at $80$ digits is a
comparison of the actual pairs.

The independent affine search was also replayed at its original
$10^6$-digit bound. It reproduced all $390\,195$ intermediate candidates
in the rectangle and all $194\,983$ on the shared domain with the
reference computation, with equality verified on the complete sets.
The rectangular generator and subsequent direct checks took about
$62$ and $8$ seconds of wall time, respectively. The same-generator
replay at $10^7$ digits and the independent replay at $10^6$ digits
are separate checks with different coverage.

\section{Bounded certificates for the persistence bound}
\label{supp:tower}

\subsection{The odd catalogue at the first product}

The odd side of the global finite bound uses \(R_3\) only up to
\(D=12\,393\,984\) digits, the upper bound on the length of the first
product. The rectangle
\[
2\le b\le20\,656\,639,\quad b\equiv0\pmod2,\qquad
0\le c\le14\,872\,780
\]
contains every \(Q=3^b5^c\in R_3\) of length at most \(D\).
These endpoints are \(\lfloor(5D-1)/3\rfloor\) and
\(\lfloor(6D-1)/5\rfloor\); they come from
\(3^5>6^3\), \(5^6>6^5\), and \(Q<6^D\).
The computation classifies all admissible pairs in this rectangle.

For \(m\ge2\) define \(\Omega_m\) as the unique \(m\)-digit word
with odd base-six digits divisible by \(3^m\). It is obtained from
\(\Omega_0=0\) by adjoining the unique \(d\in\{1,3,5\}\) for which
\(3^{m+1}\mid \Omega_m+d6^m\). If \(L(Q)\ge m\) and \(b\ge m\),
its low \(m\) digits must give \(\Omega_m\). Since
\(\Omega_m\equiv9\pmod4\) for \(m\ge2\), it has a discrete logarithm
to base \(5\) modulo \(2^m\). The identity
\(v_2(5^u-1)=2+v_2(u)\) for \(u\ge1\) gives order \(2^{m-2}\)
and determines this logarithm uniquely modulo \(2^{m-2}\).
Computing \(\Omega_{64}\) by the one-digit recurrence and
lifting discrete logarithms from \(2^3\) to \(2^{64}\) gives
\[
\begin{aligned}
 \Omega_{64}\bmod 2^{64}&=13789719609566280133,\\
 \log_5\Omega_{64}\bmod 2^{62}&=234101262368736337,\\
 \log_5 9\bmod 2^{62}&=4528172667274612038.
\end{aligned}
\]
Write the last two residues as \(\omega\) and \(\nu\), respectively.
For \(m=\min(b,64)\), the necessary class is
\(c\equiv\omega-(b/2)\nu\pmod{2^{m-2}}\).
This follows by projecting the equations to modulus \(2^m\) and
using \(Q=9^{b/2}5^c\).

We enumerate \(2\le b\le150,\ c<64\) separately, using exact
integers. This covers every potentially short case:
for \(c\ge64\) we have \(3^b5^c>3^m2^m=6^m\),
and for \(b>150\) we have \(3^b>6^{64}\).
For each even \(b\) from 2 to 62, the scanner iterates the entire
class \(c=c_0+j\,2^{b-2}\) inside the rectangle. It advances the
residue modulo \(6^{24}\) by multiplication with
\(5^{2^{b-2}}\bmod6^{24}\), and tests the residue as four blocks
of six digits. The scanner emits \(c<64\) candidates in these
progressions without the window test. For \(c\ge64\), the window
uses actual digits since \(5^{64}>6^{24}\). The \(19\,830\,373\)
terms of these progressions produce \(131\) candidates, including
the \(85\) emitted without the window test. For \(b\ge64\), one
residue modulo \(2^{62}\) is possible for each \(b\). Since
\(c_{\max}<2^{62}\), the least nonnegative representative is the
only possible \(c\). The \(10\,328\,288\) even values of \(b\)
in this range produce zero candidates in the allowed range.
Unsigned wraparound in forming \(\omega-(b/2)\nu\) preserves
the low 62 bits, and residue products modulo \(6^{24}<2^{63}\)
fit in unsigned 128-bit arithmetic.

The union of emitted pairs and the \(4\,800\) pairs in the
separate small rectangle has \(4\,846\) pairs. Python inspects each
pair by full conversion below \(6^{100}\), and otherwise by
independent exponentiation modulo \(6^{100}\). The decision about
which case applies is exact: if either exponent is at least \(200\),
the corresponding factor exceeds \(6^{100}\); all smaller
exponent pairs can be evaluated as integers. The four admissible
pairs \((b,c)\) are \((2,0),(2,1),(2,3),(4,1)\). The largest first
even digit position among the rejected endpoint pairs is 30,
counted from zero. The wrapper \texttt{verify\_odd\_cutoff.py}
reconstructs the constants and checks the endpoints of the archived
\texttt{r\_petits.cpp} scanner. This replay establishes the catalogue through \(D\).
The historical \(10^{16}\)-digit classification and its tree of
more than \(18\) billion nodes concern a larger domain.

\subsection{Inverse checks for the 17 even targets}

The direct tree counts suffixes with a product dividing some target
and value divisible by \(2^j\) at depth \(j\).
Every lower suffix of such a suffix also passes both tests: its product
divides the product of the longer word, and truncation modulo \(6^i\)
preserves divisibility modulo \(2^i\) for \(i\le j\).
Thus the tree checks every required word. Its empty level is 61.
Short words are handled by the exact scan \(2^a5^c<6^{65}\),
with an outer sequence of powers of \(2\), and for each outer term
an inner sequence obtained by multiplying by \(5\) up to the cutoff.
Among admissible words no exponent \(a\ge61\) occurs.
The short-source bound is needed because the valuation of an
integer represented by a word can exceed its length.

The first predecessor program then traverses \(0\le a\le60\),
\(130\le c\le13\,798\,008\) with inclusive endpoints.
It initializes the residue \(2^a5^{130}\bmod6^{20}\) for each \(a\).
Updating by \(r\mapsto 5r\bmod6^{20}\) uses
\(5\cdot6^{20}<2^{64}\). The twenty-digit test reads four
five-digit blocks and uses a table of \(6^5=7776\) possible
block values; each block is decoded at its full width. All
\(379\,732\) filtered pairs are recomputed from their exponents
using Python's modular exponentiation. The largest first forbidden
position is 49. A reduced box of \(798\,968\) pairs is also
compared by equality of candidate lists with a direct modular
calculation, without the recurrence in \(c\).

The second predecessor program bounds \(a\) using all digit
inventories for the 17 targets. For a target \(2^A5^B\), the
numbers of digits \(2,4,5\) are \(A-2j,j,B\)
for \(0\le j\le\lfloor A/2\rfloor\); digits \(1\) are free.
The valuation verifier reconstructs the suffix trees for these
inventories. The \(72\) inventories give \(v_2(Q)\le64\).
Each suffix tree searches all permitted extensions \(d\) with
\(2^{i+1}\mid S+d6^i\) at depth \(i+1\), within the prescribed
inventory. Whenever the inventory is exhausted, it evaluates
the valuation of the complete word, which may exceed its depth;
it also tries further \(1\)s. Every word of valuation \(u\) has
a surviving suffix at depth \(\min(u,L(Q))\) unless the finite
tree has already closed at a smaller depth, which precludes that
word. These checks bound the valuation for every length.

The integer \(P=139968\) satisfies \(5^P\equiv1\pmod{6^8}\).
For each \(a\) from 0 to 64, the second scanner tests all
\(r=0,\ldots,P-1\) for admissibility of the eight-digit expansion
of \(2^a5^r\bmod6^8\). It then visits every
\(c=r+jP\) in the interval \([130,13\,798\,008]\)
in the classes which pass. It advances the residue modulo
\(6^{20}\) by multiplication by \(5^P\bmod6^{20}\) using
128-bit products, since \(6^{40}<2^{104}\). It tests the
additional twelve digits as two blocks of six.
The \(532\,480\) admissible classes lead to \(52\,491\,268\)
pairs in the prescribed interval. The number of pairs which
pass twenty digits is \(404\,580\). The shared portion with
\(a\le60\) is identical byte for byte to the sorted output of the
first scanner. The \(24\,848\) pairs at \(61\le a\le64\)
are an additional domain. Recomputing all \(404\,580\) residues
modulo \(6^{100}\) rejects all of them, with largest first
forbidden position 56 over the enlarged domain.

For \(0\le c<130\), both calculations convert the entire integer
for every exponent pair in their respective rectangles.
The nine admissible edges into the 17 targets coincide.
The two traversals apply different sieves to the same exponent
rectangle on their common domain. Their candidate comparison and
endpoint checks were replayed. The premises of this finite
proof are the strict even classification through \(10^7\) digits,
the smaller odd classification described here, and the finite
predecessor computation.

\section{Inverse-fibre enumeration}
\label{sec:supp-fibres}

The main article uses $V$ for the $29$ digit products in its
positive-terminal table and $\mathcal H$ for the $23$ zero-free
digit products below $6^{100}$ with persistence at least three.
To exclude long digit-product predecessors of these targets, fix an admissible
inventory $I$ and multiplier $m=2^a3^b$ with $ab=0$.
The search uses the equation
\begin{equation}
 m5^x=6^L-1+\sum_{(j,d)}5(d-1)6^j,
 \qquad x=c+1,
 \label{eq:supp-fibre-identity}
\end{equation}
for the positions of digits $d>1$. At depth $t$ and period $s$,
a state consists of the exact positions $j<t$ of digits greater than $1$, a
multiset of residues $j\bmod s$ for each remaining digit type,
and the residue $L\bmod s$. Equal residues for distinct positions
are allowed.

\paragraph{Initial states.}
At $(t,s)=(0,6)$ enumerate each multiset assignment and all six
length residues. Modulo $7$, $31$ and $43$, the order of $6$
divides $6$. Compute the right-hand side of
\eqref{eq:supp-fibre-identity} modulo their product and retain it
exactly when it belongs to $m\langle5\rangle$ there. This
simultaneously enforces all three initial congruences on $x$.

\paragraph{Depth increases.}
To extend exact positions from $t-1$ to $t$, place digit $1$
or a remaining occurrence of type $d>1$ with residue
$(t-1)\bmod s$. For an actual solution with $L\ge t$, the
right-hand side modulo $p^t$ for $p=2,3$ is
\[
 V_t=-1+\sum_{j<t}5(d_j-1)6^j.
\]
Write $e=v_p(m)$. If $t\le e$, require $p^t\mid V_t$.
If $t>e$, require $v_p(V_t)=e$ and the unit
$(V_t/p^e)(m/p^e)^{-1}$ to be a power of $5$ modulo
$p^{\min(t-e,K_p)}$, where $K_2=20$ and $K_3=10$.
The modular power cycle then gives a congruence for $x$ modulo the
order of $5$. For $t>e$, the valuation equality depends only on
the residue modulo $p^t$.

\paragraph{Period doublings.}
When $s$ doubles, each group of $h$ indistinguishable occurrences
of a given digit type in class $u\bmod s$ has exactly $h+1$
distributions between $u$ and $u+s$. There are two lifts of the
length residue. The implementation enumerates the contribution of
each half of the groups modulo the first new prime, then matches
every pair of partial sums whose sum yields a residue consistent
with $m5^x$. It checks every match against all new primes in that
phase. The order of $6$ at each new prime divides the new period,
so the lifted position and length classes determine the
right-hand side. Membership after division by $m$ in the powers
of $5$ gives a congruence for $x$ modulo the order of $5$ at that
prime. Old congruences remain valid because their orders of $6$
divide the old period. At any phase, the congruences on $x$ are
jointly solvable exactly when their residues agree pairwise
modulo the corresponding greatest common divisors. Every actual
solution projects to an initial state and follows one allowed
refinement at every phase.

\begin{center}
\small
\begin{tabular}{r@{\qquad}c@{\qquad}l}
\hline
Period & Depth after the phase & Primes introduced \\
\hline
$6$   & $\max(a+3,b+2)$   & $7,31,43$ \\
$12$  & $\max(a+7,b+3)$   & $13,37,97$ \\
$24$  & $\max(a+7,b+5)$   & $1297,1678321$ \\
$48$  & $\max(a+8,b+5)$   & $17,98801,5953$ \\
$96$  & $\max(a+12,b+5)$  & $353,1697,4709377,193,8641$ \\
$192$ & $\max(a+20,b+10)$ & $2753,145601$ \\
\hline
\end{tabular}
\end{center}

\paragraph{Final subgroup test.}
At period $192$ use the additional prime
$q_*=6^{64}-6^{32}+1$. Its predecessor factors as
\[
\begin{aligned}
q_*-1={}&2^{32}3^{32}\cdot5\cdot7\cdot17\cdot37\cdot353\cdot1297\\
 &\cdot1697\cdot98801\cdot4709377 .
\end{aligned}
\]
Trial division verifies the primality of these factors. The
base $11$ satisfies the Lucas primality conditions using that
factorization. Modular powering verifies
$\operatorname{ord}_{q_*}(6)=192$ and computes
$h=\operatorname{ord}_{q_*}(5)$. If the earlier constraints give
$x\equiv A\pmod B$ and $Y$ is the right-hand side of
\eqref{eq:supp-fibre-identity} modulo $q_*$, a necessary condition is
\begin{equation}
 (Ym^{-1}5^{-A})^{h/\gcd(h,B)}\equiv1\pmod{q_*}.
 \label{eq:fibre-final}
\end{equation}
Indeed, the expression being powered must belong to the subgroup
generated by $5^B$, which has order $h/\gcd(h,B)$. The separate
integer checker reconstructs the modular logarithms and merges
their congruences for each surviving state before applying
\eqref{eq:fibre-final}. It rejects all surviving states.

\paragraph{Coverage and arithmetic.}
For each inventory $I$, the multiplier domain is
$\{2^a:0\le a\le U_2(I)\}\cup\{3^b:1\le b\le U_3(I)\}$,
including $m=1$ once. A slice contains a contiguous subinterval
of exponents of $2$ and includes the positive exponents of $3$
only in the slice starting at $a=0$. The verifier reconstructs
all inventory bounds, checks that the slices partition the
multiplier domain, and compares both the phase counts and
canonical sets before the last prime against the supplied
frontiers. The largest depth is $84$. The native search uses
unsigned $128$-bit operations for the required low bits modulo
powers of two, residues modulo $3^{18}$ for powers of three,
and signed $64$-bit products for the small-prime tests. The
final test, valuations and short search use arbitrary-precision
integers. The whole domain leaves the exponent $c$ unrestricted.

\begin{center}
\small
\begin{tabular}{lrrrrr}
\hline
Targets & Inventories & Multipliers\textsuperscript{a} & Slices &
Before $q_*$ & After $q_*$ \\
\hline
$V$ & 77 & 1444 & 82 & 2 & 0 \\
$\mathcal H\setminus V$ & 34 & 1097 & 69 & 117 & 0 \\
$3276800$ alone & 9 & 484 & 30 & 78 & 0 \\
\hline
\end{tabular}

\smallskip
{\footnotesize \textsuperscript{a}Counts pairs $(I,m)$.
The last row is a subset of the second.}
\end{center}

The referee files provide the direct enumeration, each valuation
frontier, and each modular slice. The full replay regenerates the
$151$ searches with the bounded-memory native enumerator and checks
the final arithmetic separately in Python. In the underlying
audit, the native enumerator was compared with earlier generators
on the canonical pre-final sets and, for $V$, on $443$ canonical
intermediate frontiers.

\section{Residue trees for the bounded-defect classification}
\label{supp:odd-residue}

This section details the finite search that supports the theorem
on odd products with bounded defects in the article.
All residue calculations use integer arithmetic. The analytical
cutoffs are certified separately using the rational series bounds
described below.

\subsection*{Periods and digit lifts}

For any positive $m$,
$v_2(5^m-1)=2+v_2(m)$. For positive even $m$,
$v_3(5^m-1)=1+v_3(m)$, from $v_3(5^2-1)=1$.
These identities follow by factoring the difference of powers
and then successively doubling or tripling the exponent.
In particular, odd exponents do not give $5^m\equiv1\pmod3$.

For $U(c)=(5^c-1)/4$, knowing the low $p\ge1$ digits is equivalent
to knowing $5^c$ modulo $4\cdot6^p$. The orders modulo
$2^{p+2}$ and $3^p$ are $2^p$ and $2\cdot3^{p-1}$, respectively,
with least common multiple $P_p=2\cdot6^{p-1}$.
The odd classes modulo $P_p$ are in bijection with the length-$p$
low suffixes ending in $1$. They have distinct residues
modulo $6^p$, and both sets have $6^{p-1}$ members.
The six classes above each class at the next depth therefore
give each of the six digits once.

For $Q(c)=9^k5^c$ and $b=2k$, the unique initial class at depth $b$
has period $2^{b-2}$. At depth $b+1$ this period doubles.
The difference $Q(c+2^{b-2})-Q(c)$ has valuations $b$ at $2$
and $b+1$ at $3$. After division by $6^b$, the difference of
the next digits is $3$ modulo $6$. Thus exactly one first lift
is odd. For $p\ge b+1$, dividing out $9^k$ in the congruence
for $Q$ leaves the order problem modulo $2^p3^{p-b}$. This
gives $P_p=2^{p-2}3^{p-b-1}$. Both valuations of
$Q(c+P_p)-Q(c)$ are exactly $p$. The second and higher powers of
$5^{P_p}-1$ in the expansion of $(5^{P_p})^j$ contribute zero
modulo $6^{p+1}$ after multiplication by $Q(c)$. Consequently
the six lifts $c+jP_p$ give a progression with unit increment
modulo six in the next digit.

\subsection*{Coverage and exact arithmetic}

Starting from the initial class, visit each surviving
$(p,r,b')$, where $r$ is the least nonnegative exponent in the
class and $b'$ is the remaining budget. Test $r\le C$ before
visiting. At a visited node first check whether the canonical
expansion terminates at depth $p$, equivalently $U(r)<6^p$ or
$Q(r)<6^p$. A word represented at this node has nonzero leading
digit in its $p$-digit suffix. Therefore a value below $6^p$
has exactly $p$ digits. Test before imposing a new digit, since
the next padded digit of a completed expansion would be zero.
If $r>2p+5$, then $5^r>4\cdot6^p+1$ and termination is
impossible. Otherwise compute the exact power. Visit the class
refinements that pass both their digit and budget tests.
The initial check on $Q<6^{14}$ is a separate direct enumeration.

The verifier computes complete level widths before the period
exceeds the cutoff. At $U$ depth $p$ this width is
$\sum_{i=0}^{\min(s,p-1)}\binom{p-1}{i}2^i$ with free budget $s$.
For $Q$, use the same expression with $p-2k-1$ free positions
and the budget after accounting for the first forced odd digit.
A negative budget makes that width zero. For the largest $U$
tree, the verifier also compares the entire depth profile.
The eleven cases in the article's odd-cutoff table total
$255{,}982{,}650$ visited nodes. Their greatest visited depth
is $56$.

The C++ replay uses the fixed residue modulus $4\cdot6^{48}$
for $U$ and $6^{48}/9^k$ for $Q$ through the cached depths.
These moduli are less than $2^{127}$. Reduced residues and
increments are below the modulus, so each addition before
reduction fits in the unsigned $128$-bit type. Multiplication
uses that type when the modulus is at most $2^{64}$, and
GMP otherwise. At the depth-$48$ switch the code checks that
the corresponding period exceeds $C$. It then uses GMP for
modular powers in singleton classes. An unexpectedly live
class at the depth guard aborts with an incomplete result.
The Python verifier checks cutoffs, roots, predicted widths,
each terminal word and the reported certificate.

For the cutoff arithmetic, write the argument of each logarithm
as $x2^j$ with $1\le x\le2$. Set $z=(x-1)/(x+1)$ and use
\[
 2\sum_{i=0}^{63}\frac{z^{2i+1}}{2i+1}
 \;\le\;\log x\;\le\;
 2\sum_{i=0}^{63}\frac{z^{2i+1}}{2i+1}
       +\frac{2z^{129}}{129(1-z^2)}.
\] Applying this to the reduced arguments
and to $\log2$ gives directed bounds for all inequalities used in
the analytical reduction. It also gives $\log(3/2)>0.4$ and
$K\log6(12\log2)^2>1$, which justify the approximation to the
maximum and the increase of the majorants with their budgets.

\section{Uniform counting in the even family}
\label{b6:even-count-section}

The suffix-counting mechanism is familiar from restricted-digit
powers in base three and from qualitative sparsity for digit products
\citep[Theorem~1.5]{Lagarias2009Ternary}
\citep[Theorem~2]{deFariaTresser2014}.
In base six we can bound the number of elements uniformly in the second
exponent by using the two prime factors of the modulus separately.

\begin{theorem}\label{b6:count-even}
For $L\ge1$ an integer, put $N_2(L)=\#\{Q\in R_2:L(Q)\le L\}$.
For $1\le t\le L$, set $P_t=2\cdot3^{t-1}$ and
$B_t=\lfloor(3L-1)/P_t\rfloor+1$. Then
\[
 N_2(L)\le2L(t-1)+6(t-1)^2+2L\,2^t B_t.
\]
In particular, with $\gamma=\log_3 2$,
\[
 N_2(L)\le20L^{1+\gamma}+2L\log_3 L+6(\log_3 L)^2.
\]
\end{theorem}

\begin{proof}
All relevant $(a,c)$ satisfy $1\le a\le3L-1$ and
$0\le c\le2L-1$, since $2^{3L},5^{2L}>6^L>Q$.
There are at most $2L(t-1)$ pairs with $a<t$.
For $L(Q)<t$, the exponent bounds with $L$ replaced by $t-1$
give at most $6(t-1)^2$ pairs; at $t=1$ this domain is empty.

Now take $a\ge t$ and $L(Q)\ge t$, so the lowest $t$ digits form
a word in $A_2$ whose value is divisible by $2^t$. Exactly $2^t$
such words exist. Start at the empty word and lift from length $j$
to length $j+1$, adjoining $d6^j$. At each lift divisibility by
$2^{j+1}$ forces a parity for $d$, and $A_2$ supplies two choices
in each parity. These words have distinct residues modulo $3^t$:
any two sharing such a residue also agree modulo $2^t$ and hence
modulo $6^t$, which is larger than either value. Every residue is a
unit modulo $3^t$ since the units digit is in $A_2$.

The residue of $2$ generates the units modulo $3^t$. Its order is
$2\cdot 3^{t-1}$, since $v_3(4^{3^j}-1)=j+1$ by the binomial
expansion or lifting the exponent. Write $5\equiv 2^{u_t}\pmod{3^t}$.
For each of the $2^t$ suffix residues, write it as $2^r\pmod{3^t}$.
At each fixed $c$, the possible $a$ satisfy $a+u_tc\equiv r\pmod{P_t}$,
with at most $B_t$ choices in the exponent range. There are at most
$2L$ choices for $c$. Adding the previous bounds proves the first claim.

For the second claim use $t=1+\lfloor\log_3 L\rfloor\le L$.
Then $3^{t-1}>L/3$, which gives $(3L-1)/P_t<9/2$ and $B_t\le5$.
Now $2^t\le2L^\gamma$ and $t-1\le\log_3 L$ give the displayed bound.
\end{proof}

\subsection{Finiteness at bounded successor complexity}
\begin{proposition}[(Finite sublevels of successor complexity)]\label{b6:bounded-successor}
Let $K\ge0$ be an integer. The number of $Q=2^a5^c$,
$a,c\ge0$, with digits in $A_2$ and true successor exponents
satisfying $a'+c'\le K$ is at most
\[
\sum_{j=0}^{K}3^j
 \exp\!\big((6(j+2))^{3(j+2)}(j+4)\big).
\]
Along any sequence of distinct such alphabet-restricted sources,
with no fixed budget, $a'+c'$ tends to infinity.
\end{proposition}

\begin{proof}
This is a consequence of the general bound for multiplicative
groups of Evertse, Schlickewei and Schmidt
\citep[Theorem~1.1]{EvertseSchlickeweiSchmidt2002};
see also Bugeaud and Kaneko~\citep[Remark~4.4]{BugeaudKaneko2018}
for a different approach to restrictions on smooth numbers'
digit expansions. Let $j=n_2(Q)+n_4(Q)+n_5(Q)\le a'+c'$.
Start with the length-$L$ repunit and record all exceptional digits
$d_i\in\{2,4,5\}$ at increasing positions $p_i$. Multiplying
the digit formula by five and rearranging gives the equation
\[
6^L+\sum_{i=1}^j5(d_i-1)6^{p_i}-5Q=1.
\]
Fix the ordered tuple of exceptional digits. The solution
vector lies in the group
\[
(6^L,6^{p_1},\ldots,6^{p_j},Q)
  \in \langle6\rangle^{j+1}\times\langle2,5\rangle
  \subset (\mathbb{Q}^{\times})^{j+2}.
\]
Its rank is $j+3$, since $2$ and $5$ are multiplicatively
independent. All coefficients are nonzero. Each positive term is at least $5$.
A vanishing subsum must contain the only negative term,
and its nonempty complement would consist of positive terms
summing to $1$, which is impossible. The theorem gives at
most $\exp((6n)^{3n}(R+1))$ such solutions over an algebraically closed field of
characteristic zero, here using $\mathbb C$, for $n=j+2$ variables
and a group of rank $R=j+3$. There are $3^j$ digit tuples, and distinct
sources give distinct solution vectors. This also applies to
$j=0$, including $Q=1$, and to pure powers of $5$.
Finiteness for each budget gives the sequence assertion.
\end{proof}

This cardinality bound supplies no search-height cutoff.
Fixing $a'=3$ still allows $c'$ to grow, so the proposition
does not close the weight-three case.

\section{Two exclusions for source--target coupling}
\label{supp:source-target-coupling}

Consider a source $Q=2^a5^c\in R_2$ with $f(Q)=8\cdot5^m$, where
$a\ge5$ and $L(Q)\ge5$. It has even weight $n_2(Q)+2n_4(Q)=3$
and $n_5(Q)=m$. Its last five digits are divisible by $32$ and
therefore use the entire even weight, by the minimum-weight table
in the article. Four of the six possible suffixes end in $(412)_6$
and have their two preceding digits in $\{1,5\}$. The other two
suffixes are $(21252)_6$ and $(25252)_6$. Thus the source has one
of the forms
\begin{equation}\label{supp:even-normal-forms}
  216U+152,\qquad 7776U+2912,\qquad 7776U+3776,
\end{equation}
where $U$ is a base-six word on $\{1,5\}$. The first form requires
at least two digits in $U$. In the other forms $U$ may be empty,
with value zero. The three forms give $m=n_5(U)$, $m=n_5(U)+1$
and $m=n_5(U)+2$, respectively.

\begin{lemma}[(Exclusion of the suffix $(25252)_6$)]\label{supp:exclude-c}
For $c\ge0$ there is no base-six word $U$ on $\{1,5\}$, even
allowing the empty word, with $5^c=243U+118$.
\end{lemma}

\begin{proof}
Since $5^c\equiv1\pmod4$, the equation requires $U\equiv1\pmod4$.
Every word of length at least two on $\{1,5\}$ instead has value
$1+6\equiv3\pmod4$, as higher positions contribute multiples of
four. For $U=0,1,5$ the right-hand sides are $118,361,1333$.
All exceed one and are coprime to five, which excludes $c\ge0$.
\end{proof}

\begin{lemma}[(Exclusion of the suffix $(21252)_6$ at $a=6$)]\label{supp:exclude-b6}
For $c\ge0$ there is no base-six word $U$ on $\{1,5\}$, even
allowing the empty word, with $2\cdot5^c=243U+91$.
\end{lemma}

\begin{proof}
The left-hand side is $2\pmod4$, so the equation requires
$U\equiv1\pmod4$. As above, a word of length at least two has
value $3\pmod4$. For $U=0,1,5$ the right-hand sides are
$91,334,1306$. All exceed two and are coprime to five.
\end{proof}

\begin{samepage}
\begin{corollary}\label{supp:even-source-forms}
Under the hypotheses above, $Q$ satisfies one of the following
necessary equations:
\begin{align*}
 2^{a-3}5^c&=27U+19 &&\text{for $Q=216U+152$ and $a\ge5$},\\
 2^{a-5}5^c&=243U+91 &&\text{for $Q=7776U+2912$ and $a\ge7$}.
\end{align*}
\end{corollary}

\begin{proof}
For either five-digit suffix, the empty prefix gives $2912=32\cdot91$
or $3776=64\cdot59$. Neither value has the required prime support.
For a nonempty prefix $U$ is odd. The third form in
\eqref{supp:even-normal-forms} is $32(243U+118)$ with the parenthesis
odd, so it requires $a=5$ and is excluded by Lemma~\ref{supp:exclude-c}.
For the second form $32(243U+91)$, the parenthesis is even, giving
$a\ge6$. Lemma~\ref{supp:exclude-b6} removes $a=6$. Dividing the
first form by eight and the second by $32$ gives the equations.
\end{proof}
\end{samepage}

The corollary applies within the stated weight, length and valuation
range. The source exclusions use the exact value and digits of $Q$
and hold for every value of the counter $m$.

\section{Large odd blocks and bounded-period sources}
\label{supp:large-blocks}

This section gives the original range of a consequence observed by Alexandre Lanier and a
subsequent application to periodic sources. It uses the separately audited
odd certificates G and H in the consolidated research dossier:
\begin{align*}
\text{G: }&Q=9^k5^c\in R_3,\quad 300000<L(Q)<2^{149995}
       \quad\Longrightarrow\quad 2k<\log_2 L(Q)+19.16;\\
\text{H: }&\{Q\in R_3:L(Q)\le10^{16}\}=\{9,45,405,1125\}.
\end{align*}
G uses the certified odd suffix at depth $300000$ and an affine lattice
certificate; its independent audit is A1. H uses G and the bounded odd
classification, with an independent tree replay and candidate verification
in audit A2. The records and exact archive paths are indexed in
\texttt{provenance/SOURCES\_GRANDS\_BLOCS.json}. These computations were
not repeated for this corollary. They are additional dependencies of this
section. The later extension of G is proved below in Section~\ref{supp:v15-odd-exponent}. The even-catalogue corollary in the article has separate dependencies.

\begin{corollary}[(Large blocks in an odd chain)]\label{supp:large-block-corollary}
Assume the certified inputs G and H. Let $Q_i=f^i(N)$, $i=1,2,3$,
be an exact chain in $R_3$ with $P_6(N)\ge6$, and put $D=L(Q_2)$.
Then $L(Q_3)>10^{16}$ and $D>10^{16}$.
If $10^{16}<D<2^{149995}$, each of $Q_1,Q_2$ has fewer than
$B_1(D)=\log_2D+19.16$ digits equal to three.
If $D\ge2^{149995}$, at least one has fewer than
$B_2(D)=920000\ln D$ digits equal to three.
For the corresponding word of length $\ell$, with $s$ threes, the
longest block on $\{1,5\}$ has length
\[
 H\ge\left\lceil\frac{\ell-s}{s+1}\right\rceil
 \ge\frac{D-B_j(D)}{B_j(D)+1}>10^{14}.
\]
In the first range the last bound exceeds $1.36\cdot10^{14}$ for
both words. A block here may alternate arbitrarily between one and five.
\end{corollary}

\begin{proof}
The persistences of $Q_1,Q_2,Q_3$ are at least $5,4,3$.
The values decrease strictly, so their lengths are nonincreasing.
Certificate H leaves four possibilities for $Q_3$ if $L(Q_3)\le10^{16}$.
The first two have persistence one. The remaining two, $405$ and $1125$,
have empty incoming fibres among digit products, by the article's fibre
certificate. They cannot have predecessor $Q_2$. This proves the lower
length bound; persistence three alone would not exclude them.

For $Q=9^k5^c\in R_3$, the last $\min(2k,L(Q))$ digits form the
unique odd word $\Omega_t$ divisible by $3^t$ at that depth. To see
uniqueness, the next digit $d\in\{1,3,5\}$ is fixed by
$\Omega_t/3^t+d2^t\equiv0\pmod3$. Therefore $Q_2,Q_3$ share a suffix of depth
\[
 t=\min(2k_2,D,2k_3,L(Q_3)),\qquad
 t\le v_2(9^{k_2-k_3}5^{c_2-c_3}-1).
\]
The quotient is interpreted in the two-adic rationals. Its valuation is
finite since $Q_2>Q_3$, and division by odd $Q_3$ preserves valuation.
With $\alpha=\ln3/\ln6$ and $u=\min(2k_2,2k_3)$, each length is greater
than $\alpha$ times its corresponding exponent $2k_i$.
Thus $t\ge\alpha u$; replacing $t$ directly by $u$ would be incorrect.

For two nonzero exponent differences, apply Chim's Theorem~2.1
\citep{Chim2025} to $9^{\pm1},5^{\pm1}$, with positive exponents
$|k_2-k_3|,|c_2-c_3|$. The choices of inverses preserve the heights
$\ln9,\ln5$ and convert the expression to a difference of positive
powers times a two-adic unit. The bases are multiplicatively independent
by their valuations at three and five. The local and normalized global
degrees are one, $g=1$, and the constants for the prime two are
$C=4250,Z_1=4$. Since both values are below $6^D$,
\[
 b'<\frac{2D\ln6}{\ln9\ln5},\qquad b'\ln2<D.
\]
The constant terms in Chim's maximum are
$1000\ln2<779$ and $180(2\ln2+4.85)\ln2<779$. Hence
\[
 t<K_2\max(779,\ln D),\qquad
 K_2=\frac{8500(2\ln2+4.85)\ln9\ln5}{(\ln2)^3}.
\]
Exact rational interval arithmetic gives $K_2<562883$ and
$K_2/\alpha<918022<920000$.
If a difference vanishes, use
$v_2(5^v-1)=2+v_2(|v|)$ or $v_2(9^v-1)=3+v_2(|v|)$ instead.
These smaller bounds also satisfy the common inequality.
Both differences cannot vanish. Finally
$u=\min(n_3(Q_1),n_3(Q_2))$ by the exact transitions.

In the first range, both $L(Q_2)$ and $L(Q_3)$ lie in G's domain.
Apply G separately. In the second range,
$\ln D\ge149995\ln2>779$, and the minimum bound suffices.
The boundary $D=2^{149995}$ belongs to this second range.

The $s$ threes separate $s+1$ possibly empty blocks, of total length
$\ell-s$. This proves the ceiling bound, including $s=0$.
The expression $(D-s)/(s+1)$ decreases in $s$, and $\ell\ge D$.
For $F(D)=(D-B(D))/(B(D)+1)$ the derivative has the sign of
$B+1-(D+1)B'$, positive for both functions on their respective domains.
The certificate \texttt{code/certify\_large\_blocks.py} gives
$F_1(10^{16})>136405457933176$.
At the second boundary, $B_2<920000\cdot150000$, and already $2^{100}$
exceeds $10^{14}(920000\cdot150000+1)+920000\cdot150000$.
This proves the strict threshold without constructing a large digit block.
\end{proof}

For the selected word one also has
\[
 \frac H\ell\ge\frac{1-B_j(D)/D}{B_j(D)+1}.
\]
Neither bound controls the number of changes between one and five.
Two such blocks are consequences of the two inventory bounds,
not independent tests on the chain.

\subsection{An effective bound for periodic source forms}
Let $P$ be a nonempty word on $\{1,5\}$, of length $p$ and value $V$.
Write $P^q$ for $q\ge1$ copies, not an arithmetic power. Use
\[
\begin{array}{c|c|r|r}
 k&S_k&\sigma_k&K_k=6\cdot4^k\\\hline
 1&113&5&24\\2&31513&53&96\\
 3&1111513&77&384\\4&535111513&1445&1536
\end{array}
\]
where $(S_k)_6=9^k\sigma_k$ and $|S_k|=2k+1$.
For $k=1,3$, let the head $A$ be a word $U3$ with $U$ on $\{1,5\}$,
possibly empty, and put $h=|A|$. For $k=2,4$, take the empty head,
$A=0,h=0$. A word and its value are distinguished by context.

\begin{proposition}[(Bounded repetitions)]\label{supp:periodic-bound}
Suppose $Q=(AP^qS_k)_6=9^k5^c$. Put
\[
 r=\begin{cases}h+2,&k=1,\\3,&k=2,\\h+4,&k=3,\\5,&k=4.\end{cases}
\]
Then $q<10^8(p+r)^2$ and $L(Q)<10^8p(p+r)^2+h+2k+1$.
If $p+r\le10^6$, the sharper bounds are
$q<35100000(p+r)$ and $L(Q)<35100000p(p+r)+h+2k+1$.
Under certificate H, no such source exists for any $q\ge1,c\ge0$
in any of the following domains:
\[
\begin{array}{c|c|c}
 k&\text{head}&\text{period bound}\\\hline
 1&3&p\le16877\\2&\text{empty}&p\le16877\\
 3&3&p\le16876\\4&\text{empty}&p\le16876\\
 1&U3,\ h\le100&p\le16828\\3&U3,\ h\le100&p\le16827
\end{array}
\]
The period need not be minimal.
\end{proposition}

\begin{proof}
Set $d=6^p-1$ and abbreviate $K=K_k,\sigma=\sigma_k$.
The exact concatenation equation is
\[
 d5^c=a6^{pq}+b,\quad a=K(Ad+V),\quad b=\sigma d-KV,
 \quad a+b=(KA+\sigma)d.
\]
All exterior digits remain. Since $3\mid A$ when the head is present,
$v_3(a)=1$ and $v_3(b)=0$. Also $8\mid a$ and $b$ is odd.
For $\beta=-b/a$, therefore, $v_3(\beta)=-1$ and $v_2(\beta)\le-3$.
These unequal valuations prove that $6^p$ and $\beta$ are
multiplicatively independent, including when $\beta<0$.
In particular $b\ne0$.

Let $e=v_5(KA+\sigma)$. We claim $c-e>pq$.
For a nonempty head, $5^c>KA6^{pq}$ and $5^e\le KA+\sigma$.
Since $KA>5\sigma$, $KA/(KA+\sigma)>5/6$; as $pq\ge1$, the claim follows.
For an empty head, length gives $5^c\ge4^k6^{pq}$, and $e=0,1$
for $k=2,4$, respectively, again proving the claim.

Unequal valuations of $a,b$ at five would imply $c\le e$ by the
valuation of their sum. They thus have a common valuation
$v\le v_5(d)+e$, and
\[
 v_5((6^p)^q-\beta)=v_5(d)+c-v\ge c-e>pq.
\]
The bases are five-adic units; this inequality also forces
$\beta\equiv1\pmod5$, so $g=1$.
Choose $\ln A_1=p\ln6$ and $\ln A_2=(p+r)\ln6$.
The coefficient bounds $\max(a,|b|)<6^{p+r}$ prove the latter
height estimate. Both heights also exceed the floor $\ln5$.

Apply Chim's Theorem~2.1 at the prime five, with normalized degree one,
$C=3300,Z_1=3/2$, and exponents $q,1$. Here $b'\ln5<q+1$.
Rational interval arithmetic gives
\[
 \frac{3300(5/4)((3/4)\ln5+4.85)(\ln6)^2}{(\ln5)^3}<20000,
\]
and both fixed terms in the theorem's maximum are below $1755$.
Consequently $q<20000(p+r)\max(\ln(q+1),1755)$.
For $z=p+r\ge4$, this cannot hold when $q\ge10^8z^2$.
At that boundary $q/(20000z)=5000z>1755$ and
$\ln(q+1)<20+2\ln z<5000z$.
The difference $q/(20000z)-\ln(q+1)$ increases thereafter.
This proves the two effective bounds.

For $z\le10^6$, this can be sharpened. Put $q_0=35100000z$.
Then $q_0/(20000z)=1755$ and
$\ln(q_0+1)<\ln(10^{14})<1755$. The same increasing difference
excludes every $q\ge q_0$, proving the sharper bounds.

Each domain in the table has strict length bound below $10^{16}$.
For example the first two have strict upper bound at most
$35100000\cdot16877\cdot16880+5=9999419976000005$.
H reduces any source to four exceptions, all with at most four digits.
The displayed words have at least five, so none is an exception.
The finite remainder is covered by an existing certificate.
\end{proof}

The proposition excludes specified infinite source subfamilies.
It does not show that the arbitrary blocks of
Corollary~\ref{supp:large-block-corollary} are periodic, permit
unbounded exterior height at fixed constants, or exclude an entire
incoming fibre. The research dossier records the modular pilot,
independent checks, and counterexamples to specified relaxations.
The general odd chain problem remains open.

\section{Description bounds in the odd laboratory and beyond}
\begin{proposition}\label{supp:v15-period}
Write a positive $\{2,3,5\}$-smooth integer $W$ with nonzero last
digit as $A\,P^q\,S$ in canonical base six. Put $h=|A|,s=|S|,p=|P|\ge1$,
$N=pq$, $q\ge1$ and $T=p+h+s$. Then $N<1286T$ and $L(W)<1287T$.
\end{proposition}
\begin{proof}
Use the same letters for the integer values of the head and tail;
let $V$ be the value of the motif, $d=6^p-1$,
$a=(dA+V)6^s$, $b=dS-V6^s$. Then $dW=a6^N+b$,
$0<a<6^T$, $0<|b|<6^{p+s}$ and $6\nmid b$, since $dW$ is nonzero
modulo six. The case $N<3(p+s)$ already satisfies the conclusion.
Otherwise $v_2(b),v_3(b)<N$. Thus the $2,3$-part of $W$ divides $b$ and,
with $c=v_5(W)$ and $\mu=\log_6 5$, size gives $N<p+1-h+\mu c$.
If $v_5(a)\ne v_5(b)$, or if the valuations agree and $-b/a$
is not $1\bmod 5$, then $\mu c<T$. For the other cases put
$w=v_5(a)=v_5(b)$ and $\beta=-b/a$. Multiplicative dependence gives
$\beta=6^j$ (a possible minus sign is excluded modulo five), $|j|<T$,
$j\ne N$, and $v_5(6^N-\beta)=1+v_5(N-j)$. Consequently $x=N/T$
satisfies $x<3+\mu+[1+\ln(x+1)]/\ln6$, which excludes $x\ge1286$.

In the independent case apply Bugeaud's rational two-logarithm
estimate \citep[Theorem 2]{Bugeaud1999Padic}, in the signed formulation
of his notes (Theorem I). The units $6,\beta$ satisfy $g=E=1$ at
five; the admissible log-heights are $\ln6,T\ln6$. The reduced
parameter times $\ln5$ is $\mu(x+1)$. Since $a+b=d(A6^s+S)$,
$\mu(w-v_5(d))<h+s$ unless $h=s=0$, which gives $\beta=1$.
In particular $T\ge2$. The second estimate of the cited theorem gives
\[
 x<1.5+\frac{53.8\ln6}{(\ln5)^3}
 \max\{\ln(\mu(x+1))+0.4,\,4\ln5,\,5\}^{\,2}.
\]
At $1286$ the right side is below $1285.820$. Beyond this point
the ratio of the squared maximum to $x-1.5$ decreases, as is seen
by differentiating each positive branch. Rational enclosures of the
constants are provided in the reproducibility package. This proves
the first inequality; $L=h+N+s<1287T$ follows.
\end{proof}

Certificate H now excludes additional $R_3$ products with
$T\le7\,770\,007\,770\,007$. This is a description bound on individual
sources. It allows $9,45,405,1125$ in their actual domains. Chim's
Theorem 2.1 \citep{Chim2025} with bases $6,-b/a$ and exponents $N,1$
also gives $v_5(W)<19242T\max\{1755,\ln(N+1)\}$; the earlier refinement
of the periodic-source argument gives the description threshold
$329\,650\,294$ outside H. At the bottom, write $W=u5^c$ odd, $c\ge2$.
For a periodic suffix of length $n=N+s$, $\beta'=b/(du)$ is odd and
$v_2(5^c-\beta')\ge n$ when the periodic upper coefficient is nonzero.
Taking $6^{T'}\ge\max(6^{p+s},du)$, $T'\ge1$, the independent case
of the same theorem at two gives $n<459011T'\max(\ln c,779)$.
Dependent bases give $n\le 2+\log_2(c+2T')$. The previous section
preserves the original large-block argument of Alexandre Lanier and
its restrictions on arbitrary binary mixtures.

\begin{proposition}[(Decidability for a specified positive target)]
Let $f(W)=U\ge1$, where $W$ is a base-six digit product.
With $m=2\Omega(U)+1$ and $\Omega(1)=0$, one has
$L(W)<(12\cdot10^{16}m)^{2m}$.
\end{proposition}
\begin{proof}
$W$ has no zero digit and is $\{2,3,5\}$-smooth. For a run of
$r\ge1$ equal digits $d$ preceded by $H$ digits of value $A$, let $s$
and $S$ be the length and value of the remaining tail.
Then $5W=K6^{L-H}+E$, $K=5A+d>0$, $E=5S-d6^s$.
Here $E\ne0$: reduction modulo five leaves only $d=0$ or $5$;
the first would give a trailing zero and the second $S=6^s$.
Also $|E|\le5\cdot6^s$.
Hence $0<|\ln(5W/(K6^{L-H}))|\le30\cdot6^{-r}$. Writing
$W=2^a3^b5^c$, the form has bases $2,3,5,K$ and coefficients
$a-L+H,b-L+H,c+1,-1$. By \citep[Corollary 2.3]{Matveev2000},
$B^*\le4L$, the product of the admissible log-heights is at most
$8(H+1)$ after deleting trivial terms, and $C_1\le2^{44}$.
This implies $H+r+1\le10^{16}(H+1)(1+\ln(4L))$. At most
$\Omega(U)$ digits differ from one, hence there are at most $m$ runs.
Iteration and $\ln z\le z/2$ for $z=(1+\ln(4L))/m$ give the bound.
Testing the finitely many exponent vectors completes the decision.
\end{proof}

\section{Extending the odd exponent certificate}\label{supp:v15-odd-exponent}
\begin{theorem}
For $Q=9^k5^c\in R_3$ and $300000<L=L_6(Q)<2^{524283}$,
\[
                         2k<\log_2 L+19.16 .
\]
\end{theorem}
\begin{proof}[(computer-assisted)]
Set $M=2^{20}$ and $q=2^{M-2}$. The unique $M$-digit odd word
$\Omega_M$ divisible by $3^M$ satisfies $\Omega_M\equiv1\pmod4$.
Fix the residues $v,\lambda\bmod q$ defined by
$5^v\equiv9$ and $5^\lambda\equiv\Omega_M\pmod{2^M}$.
These determine the residues uniquely since $v_2(5^u-1)=2+v_2(u)$
for positive $u$. For $L\ge M$, set $m=\min(2k,M)$. The last $m$
digits imply $c\equiv\lambda-kv\pmod{2^{m-2}}$. For the shorter
lengths in the theorem the preceding certificate G applies.

For $2\le k\le M/2$, the least residue $a_k$ modulo $2^{2k-2}$
is positive. The complete table gives $a_k\ge2^{2k-19}$ except
at $k=356718$, where $a_k$ has $713417$ binary digits.
This exception requires $c\ge2^{713416}$ and hence lies outside
the stated range. In all other cases, the exact comparisons
$5^{11133}>6^{10000}$ and
$11133^{100}<2^{16}10000^{100}$ give
$2^{2k-19}\le c<2^{0.16}L$. The case $k=1$ is immediate.

For $2k\ge M$, the pair $(k,c)$ belongs to the affine lattice
$c+vk\equiv\lambda\pmod q$. The certified homogeneous basis
$(u,w)$ has absolute determinant $q$. Put $A=\lVert u\rVert^2$;
the checker verifies $A\le\lVert w\rVert^2$ and
$2|u\cdot w|\le A$. It checks also a representative $p$ in the
affine class whose two basis coordinates lie in $[-1/2,1/2]$.
At any other point one of the coordinates $x,y$ has modulus
at least $1/2$. Then
$\lVert xu+yw\rVert^2\ge A(x^2-|xy|+y^2)\ge A/8$, giving
infinity norm at least $\sqrt A/4$. With $E=524283$, the
certificate verifies $A\ge16\cdot2^{2(E+1)}$ and
$\lVert p\rVert_\infty\ge2^{E+1}$ (both components of $p$ are
positive at this level). Thus $\max(k,c)\ge2^{E+1}$, whereas
$L>k$ and $L>(4/5)c$ since $5^5>6^4$. This excludes the entire
large-$k$ case in the stated length range.
\end{proof}

The archive records an intermediate certificate with $M=2^{19}$,
$E=262139$ and no exceptional table index. For each level the
verifier parses the complete odd word and checks divisibility by
$3^M$. A direct integer binomial expansion evaluates both modular
powers independently of the logarithm producer. A second table
calculation and the integral index, reduction and centring checks
are provided in campaign C04, \texttt{extension\_G}.
Applying the theorem to $Q_2,Q_3$, whose respective predecessors
contain $2k_2,2k_3$ threes, extends the first range of
Corollary~\ref{supp:large-block-corollary} to $D<2^{524283}$.
The classification H through $10^{16}$ digits is the same input.

\section{At least 24 runs in a specified odd prefix}
\begin{proposition}
Suppose $t\ge0$, $Q=(B31513)_6=81\cdot5^{5+8t}$,
$B\in\{1,5\}^{*}$ and $n_1(B)\ge7$. Then $J(B)\ge23$, where
$J(B)$ counts changes between consecutive digits of $B$.
\end{proposition}
\begin{proof}[(computer-assisted)]
The value of $B$ is $B_t=(5^{5+8t}-53)/96$. Let $\ell=|B|$,
and write $h,d$ for its leading and units digits.
The digit-difference identity yields
\[
  (5B_t+d-h6^\ell)/4
    =\sum_{i:\, d_{i-1}\ne d_i}\epsilon_i6^i,\qquad
     \epsilon_i=(d_{i-1}-d_i)/4\in\{-1,1\}.
\]
Modulo $6^H-1$, the minimum total absolute weight of a cyclic
signed-digit representation of the residue is a lower bound on
$J(B)$. Grouping equal positions preserves the residue and never
increases weight. In an optimum every coefficient has absolute
value at most three, since carrying six to the next position
reduces the weight whenever a coefficient has absolute value at
least four. The exact cyclic minimum is obtained from the ordinary
digits $e_i$ using coefficients $e_i+r_i-6r_{i+1}$, with
$r_i\in\{0,1\}$ and $r_0=r_H$. Indeed a bounded signed word
represents $z$ or $z-(6^H-1)$ for the ordinary residue $z$;
the elementary digit carries for these two alternatives supply
the two initial states. Finally $J(B)\equiv\mathbf1_{h\ne d}
\pmod2$.

The enumeration retains the same $t$, length class and end digits
across all three moduli. At $H=24$ it uses a period of $419580$ for
$t$, the admissible true suffix modulo $324$, and an eight-digit
suffix refinement; short canonical words are tested separately.
After the signed lower bounds and the lifting to $H=30$, exactly
$321$ compatible pairs of classes remain at threshold 22. At
$H=60$, each pair has $686701$ lifts of $t$ and a fixed length
class modulo 60. Of the $220\,431\,021$ resulting possibilities
none attains weight at most 22 after the necessary parity test
and the inherited lower bounds. A separate C++/GMP scan repeats
these final lifts; its digitwise bound leaves 68, all excluded by
exact dynamic programming. Intermediate classes, orbit periods,
the complete coverage table and both reproductions are in campaign
C07. Every length is covered by a residue class. Because $n_1(B)\ge7$
the prefix is nonempty and therefore has $J(B)+1\ge24$ runs.
\end{proof}
This restriction precedes any height requirement on the true
target $9\cdot5^{n_5(B)+1}$ and does not classify the case of
exactly 24 runs.

\section*{Data Access Statement}
The source programs, exact certificates, archived run records and
historical dependencies are provided in the accompanying archive
\texttt{Reproducibility\_base6\_v15.zip}. Its README and claim-to-file map
identify the components needed for each principal result and distinguish
short checks from full computational replays. No public repository
identifier has yet been assigned to this version of the archive.

\begin{acknowledgements}
The authors report no competing interests.
\end{acknowledgements}

\bibliographystyle{plainnat}
\bibliography{references}
\affiliationone{Alexandre Lanier\\
Corresponding author\\
ENAC Toulouse\\
Toulouse, France\\
\href{https://orcid.org/0009-0009-1254-5503}{\textup{ORCID: 0009-0009-1254-5503}}
\email{alexandrelanier@proton.me}}\unskip\hspace{-5pt}%
\affiliationtwo{Olivier Ami\\
LAMCUBE Centrale Lille\\
France
\email{olivier.ami@protonmail.com}}

\end{document}